\documentclass[11pt,reqno]{amsart}
\usepackage[T1]{fontenc}
\usepackage{lmodern,amssymb,mathtools,microtype,booktabs,needspace,graphicx,array}
\usepackage[letterpaper,margin=1.08in]{geometry}
\usepackage{xcolor}
\usepackage{tikz-cd}
\usepackage[colorlinks=true,linkcolor=blue,citecolor=blue,urlcolor=blue]{hyperref}
\hypersetup{pdftitle={Zero-cycles and inequivalent embeddings of smooth affine varieties into affine space},pdfauthor={Timofey Fedorov},pdfsubject={Automorphisms of affine space and zero-cycles}}

\newtheorem{theorem}{Theorem}[section]
\newtheorem{proposition}[theorem]{Proposition}
\newtheorem{lemma}[theorem]{Lemma}

\newtheorem{maintheorem}{Theorem}
\newtheorem{maincorollary}[maintheorem]{Corollary}

\theoremstyle{definition}
\newtheorem{definition}[theorem]{Definition}
\theoremstyle{plain}

\newcommand{\CC}{\mathbb{C}}
\newcommand{\PP}{\mathbb{P}}
\newcommand{\OO}{\mathcal O}
\newcommand{\cN}{\mathcal{N}}
\newcommand{\ZZ}{\mathbb{Z}}
\newcommand{\QQ}{\mathbb{Q}}

\DeclareMathOperator{\im}{Im}

\numberwithin{equation}{section}

\newcommand{\A}{\mathbb A}
\newcommand{\Gm}[1]{\mathbb G_{\mathrm m,#1}}
\DeclareMathOperator{\CH}{CH}
\DeclareMathOperator{\Aut}{Aut}
\DeclareMathOperator{\Spec}{Spec}

\title[Zero-cycles and embeddings of affine varieties into affine space]{Zero-cycles and inequivalent embeddings\\
of smooth affine varieties into affine space}
\author{Timofey Fedorov}
\address{National Research University Higher School of Economics, Moscow, \mbox{Russia}.}
\email{tsfedorov@edu.hse.ru}
\date{}
\subjclass[2020]{Primary 14R10, Secondary 14C25}
\keywords{Affine varieties, automorphisms of affine space,
higher Chow groups, zero-cycles}

\begin{document}
\raggedbottom
\begin{abstract}
We prove that every smooth non-rational affine curve over $\CC$
admits uncountably many closed embeddings into $\A^3_{\CC}$
whose images lie in pairwise distinct $\Aut_{\CC}(\A^3_{\CC})$-orbits.
More generally, let $X$ be a smooth affine complex variety of
dimension $n\geq1$ with $\CH_0(X)\otimes_{\ZZ}\QQ\ne0$.
We construct an algebraic family of closed embeddings
$i_t\colon X\hookrightarrow\A^{2n+1}_{\CC}$ parametrized by the
punctured affine line, such that each $\Aut_{\CC}(\A^{2n+1}_{\CC})$-orbit
of closed $n$-dimensional subvarieties of $\A^{2n+1}$ contains $i_t(X)$ for at most countably
many $t\in\CC^\times$.
\end{abstract}
\maketitle
\tableofcontents

\section*{Introduction}

In the introduction we work over $\CC$ unless otherwise stated.
Let $X$ be a smooth affine variety of dimension $n\geq1$.
Then $X$ admits a closed embedding into $\A^{2n+1}$.
Bloch, Murthy, and Szpiro \cite[Lemma~2.7]{BlochMurthySzpiro}
showed that if the top Segre class $s_n(T_X)$ is nonzero in
$\CH_0(X)$, then $X$ admits no closed embedding into $\A^{2n}$.

Let $m\geq2n+1$ be an integer, and let
$i,j\colon X\hookrightarrow\A^m$ be closed embeddings.
One may ask whether there exists an automorphism
$\Phi\in\Aut(\A^m)$ such that $j=\Phi\circ i$.
If so, we say that $i$ and $j$ are \emph{equivalent}.

We say that the embedded varieties $i(X)$ and $j(X)$ are
\emph{equivalent} if there exists an automorphism
$\Phi\in\Aut(\A^m)$ such that $\Phi(i(X))=j(X)$.
Equivalently, there exist $\Phi\in\Aut(\A^m)$ and
$\sigma\in\Aut(X)$ such that
\[
                 j=\Phi\circ i\circ\sigma.
\]

The extension theorem of Kaliman and Nori--Srinivas
\cite{Kaliman,SrinivasEmbedding} states that if $m\geq2n+2$,
then any two such embeddings are equivalent.

Suppose now that $m=2n+1$. The question raised by
Srinivas \cite[Remark~3]{SrinivasEmbedding}
and Kaliman \cite[Introduction]{KalimanAnalytic} takes the
following form. Given any two closed embeddings
$i,j\colon X\hookrightarrow\A^{2n+1}$, must the isomorphism
\[
             j\circ i^{-1}\colon i(X)\longrightarrow j(X)
\]
extend to an algebraic automorphism of $\A^{2n+1}$?

Kaliman proved that the analytification of the morphism
$j\circ i^{-1}$ always extends to a biholomorphism of
$\CC^{2n+1}$ \cite[Theorem~0.1]{KalimanAnalytic}.
See also \cite[Theorem~1.1]{FellerStampfli}.

Theorem~\ref{thm:continuum} shows that if
$\CH_0(X)\otimes_{\ZZ}\QQ\ne0$, then there exist closed
embeddings $i,j\colon X\hookrightarrow\A^{2n+1}$ such that
no algebraic automorphism of $\A^{2n+1}$ carries $i(X)$
onto $j(X)$.

\Needspace{6\baselineskip}
\begin{maintheorem}\label{thm:continuum}
Let $X$ be a smooth affine complex variety of dimension $n\geq1$.
Suppose that $\CH_0(X)\otimes_{\ZZ}\QQ\ne0$.
Then there exists a closed immersion
\[
 i\colon X\times_{\CC}\Gm{\CC}\hookrightarrow
          \A^{2n+1}_{\CC}\times_{\CC}\Gm{\CC}
\]
over $\Gm{\CC}$ with the following property.
For $t\in\CC^\times$, let $i_t\colon X\hookrightarrow\A^{2n+1}_{\CC}$
be the base change of $i$ along $t\colon\Spec\CC\to\Gm{\CC}$.
For each $\lambda\in\CC^\times$,
there are at most countably many $\mu\in\CC^\times$ for which
there exists an automorphism of $\A^{2n+1}_{\CC}$ that carries
$i_\lambda(X)$ onto $i_\mu(X)$.
\end{maintheorem}

Let $\overline X$ be a smooth compactification of $X$.
For $n=1$, we have $\CH_0(X)\otimes_{\ZZ}\QQ\ne0$ if and
only if $\overline X$ has positive genus. For $n\geq2$,
the Mumford--Roitman theorem \cite[Corollary~3.2]{SrinivasCycles}
gives
\[
 H^0(\overline X,\Omega^n_{\overline X})\ne0
 \quad\Longrightarrow\quad
 \CH_0(X)\otimes_{\ZZ}\QQ\ne0.
\]
The reverse implication would follow from the affine Bloch
conjecture \cite[Conjecture~7.3 and the discussion following
Theorem~7.5]{SrinivasCycles}.

\Needspace{4\baselineskip}
\begin{maincorollary}\label{cor:compact}
The conclusion of Theorem~\ref{thm:continuum} holds for every
smooth affine complex variety $X$ of dimension $n\geq1$ that
admits a smooth compactification carrying a nonzero regular
$n$-form.
\end{maincorollary}

In their 2016 paper, Blanc, Furter, and Poloni
\cite[Remark~3.3]{BlancFurterPoloni} wrote that no example
was known of a smooth affine curve with two inequivalent
embeddings into $\A^3$.
Corollary~\ref{cor:compact} implies that every
smooth non-rational affine curve admits uncountably many
closed embeddings into $\A^3$ with pairwise inequivalent images.

We now outline the proof of Theorem~\ref{thm:continuum}.
Let $X$ satisfy the hypotheses of the theorem and put $N=2n+1$.
Let $s_n(T_X)$ be the top Segre class of the tangent bundle of $X$.
Using Lemma~\ref{lem:point-classes}, we choose distinct points
$P,Q\in X(\CC)$ such that
\[
 [P]+[Q]\notin\operatorname{span}_{\QQ}\{s_n(T_X)\}
                       \quad\text{in }\CH_0(X)_{\QQ}.
\]

For this pair of points, we choose a morphism $f\colon X\to\A^{2n}$
and regular functions $u,h\in\CC[X]$ as in Proposition~\ref{prop:family}.
Put $a_t=(f,u+th)$ for $t\in\CC$. The morphism
\[
 a\colon X\times\A^1\longrightarrow\A^N\times\A^1,\qquad
 (x,t)\longmapsto(a_t(x),t),
\]
is finite and unramified. Its restriction over $\Gm{\CC}$ is
the closed immersion $i$ of Theorem~\ref{thm:continuum}.

For every algebraically closed extension $\Omega/\CC$, the
only unordered pair of distinct points of $X(\Omega)$ identified
by $a_0$ is $\{P_\Omega,Q_\Omega\}$. For the difference map
\[
 \Delta_a\colon X\times X\times\A^1\longrightarrow\A^N,\qquad
 (x,y,t)\longmapsto a_t(y)-a_t(x),
\]
the differential
\[
 d_{(P,Q,0)}\Delta_a\colon
 T_PX\oplus T_QX\oplus\CC\longrightarrow\CC^N
\]
is an isomorphism.

Let $\xi\colon\Spec\CC(t)\to\A^1$ be the generic point of $\A^1$.
The base change of $a$ along $\xi$ is a closed embedding
\[
 a_\xi\colon X_{\CC(t)}\hookrightarrow\A^N_{\CC(t)}.
\]
To compare the embedded varieties $a_\lambda(X)$ and $a_\mu(X)$
for $\lambda,\mu\in\CC^\times$, we use the residue at $t=0$ of
a higher Chow class associated with $a_\xi$.
Lemma~\ref{lem:collision} identifies this residue with
$[P]+[Q]$ in $\CH_0(X)_{\QQ}$.

The construction of the higher Chow class involves an auxiliary
choice. Let $\mathcal H$ be the total space of the vector bundle
$\mathcal{H}\!om_X(T_X\oplus\OO_X,\OO_X^{\oplus N})$.
Let $W\subset\mathcal H$ be the closed subscheme of maps of
rank at most $n$, defined by the maximal minors of the universal
homomorphism. Its complement $\mathcal U=\mathcal H\setminus W$
is the locus of injective maps. By Proposition~\ref{prop:determinant},
we may choose a class
\[
 \theta\in\CH^{n+1}(\mathcal U,1)_{\QQ}
       \qquad\text{such that}\qquad \partial_W\theta=[W],
\]
where $\partial_W$ is the boundary map in Bloch's localization
sequence for $W\subset\mathcal H$.

To each closed embedding $i\colon X\hookrightarrow\A^N$ we
associate a class $\eta_\theta(i)\in\CH^{n+1}(X,1)_{\QQ}$
(Definition~\ref{def:embedding-class}).
For any two such embeddings $i,j$, the difference
$\eta_\theta(j)-\eta_\theta(i)$ is independent of the choice of
$\theta$.

For $\Phi\in\Aut_{\CC}(\A^N)$, write $D\Phi$ for its Jacobian
matrix and $J(\Phi)=\det D\Phi\in\CC^\times$ for its Jacobian
determinant. Proposition~\ref{prop:jacobian} gives the
transformation formula
\[
 \eta_\theta(\Phi\circ i)-\eta_\theta(i)
             =-s_n(T_X)\cdot\{J(\Phi)\},
\]
where $\{J(\Phi)\}\in\CH^1(\Spec\CC,1)_{\QQ}$ is the class
of the unit $J(\Phi)$.

Let $\theta_{\CC(t)}$ be the pullback of $\theta$ to
$\mathcal U_{\CC(t)}$. Postcomposing $a_\xi$ with an
automorphism of $\A^N_{\CC(t)}$ changes the residue of
$\eta_{\theta_{\CC(t)}}(a_\xi)$ at $t=0$ by an integral
multiple of $s_n(T_X)$ (see \eqref{eq:jacobian} and \eqref{eq:residue-product}).

Fix a closed embedding $i\colon X\hookrightarrow\A^N$.
In the standard coordinates on $\A^N$, its differential is an
inclusion of vector bundles $di\colon T_X\hookrightarrow\OO_X^{\oplus N}$.
Let $\mathcal T_i\subset V=X\times\A^N$ be the total space of
the subbundle $\im(di)$. Put $M_i=V\setminus\mathcal T_i$ and
let $\rho\colon M_i\to X$ be the projection.
To construct $\eta_\theta(i)$, we compare two classes in
$\CH^{n+1}(M_i,1)_{\QQ}$, one obtained from $di$ and the other
from the difference map
$\Delta_i\colon X\times X\to\A^N$, $(x,y)\mapsto i(y)-i(x)$.

Let $\mathbf w$ be the section of $\OO_{M_i}^{\oplus N}$ given
by the coordinates on the factor $\A^N$ of $V$.
The homomorphism of vector bundles
\[
 \rho^*T_X\oplus\OO_{M_i}\hookrightarrow\OO_{M_i}^{\oplus N},
 \qquad (v,c)\longmapsto(\rho^*di)(v)+c\mathbf w,
\]
defines a morphism $m_i\colon M_i\to\mathcal U$ over $X$.
The first class is $m_i^*\theta$.

To pass from $\Delta_i$ to $di$, we use deformation to the
normal cone of the diagonal in $X\times X$.
Let $\A^1_s$ be an affine line with coordinate $s$ and let
$Z\subset V\times\A^1_s$ be the scheme-theoretic closure
of the image of
\[
 X\times X\times\Gm{\CC}\longrightarrow V\times\A^1_s,\qquad
 (x,y,s)\longmapsto\left(x,\frac{\Delta_i(x,y)}s,s\right).
\]
For $c\in\CC$, let $Z_c$ be the fiber of $Z\to\A^1_s$ at $s=c$.

Let $\beta\in\CH^{n+1}(\A^N\setminus i(X),1)_{\QQ}$ be the
unique class with boundary $[i(X)]$. By Lemma~\ref{lem:normalization},
there is a unique class
$\widetilde\beta\in\CH^{n+1}((V\times\A^1_s)\setminus Z,1)_{\QQ}$
with boundary $[Z]$ whose restriction to $s=1$ is the pullback
of $\beta$ along
$V\setminus Z_1\to\A^N\setminus i(X)$, $(x,w)\mapsto i(x)+w$.
The fiber of $(V\times\A^1_s)\setminus Z$ at $s=0$ is
$V\setminus Z_0=M_i$. Restricting $\widetilde\beta$ to this
fiber defines the second class
$\widetilde\beta|_{s=0}\in\CH^{n+1}(M_i,1)_{\QQ}$.

The two classes have the same boundary
$[\mathcal T_i]\in\CH^0(\mathcal T_i)_{\QQ}$
(Lemma~\ref{lem:tangent-boundary} and Proposition~\ref{prop:normal-cone}).
In Definition~\ref{def:embedding-class}, we characterize
$\eta_\theta(i)$ by the identity
\[
 \rho^*\eta_\theta(i)=\widetilde\beta|_{s=0}-m_i^*\theta
                  \quad\text{in }\CH^{n+1}(M_i,1)_{\QQ}.
\]

Let $\Phi\in\Aut_{\CC}(\A^N)$ and put $j=\Phi\circ i$.
The matrix $i^*(D\Phi)$ defines an $\OO_X$-linear automorphism
of $\OO_X^{\oplus N}$. The induced $X$-automorphism $\Psi_0$ of
its total space $V=X\times\A^N$ carries $\mathcal T_i$ onto
$\mathcal T_j$ and restricts to an isomorphism
$\Psi_0^\circ\colon M_i\xrightarrow{\sim}M_j$.
For $\ell=i,j$, write $\widetilde\beta_\ell$ for the class
characterized by \eqref{eq:normalization} for the embedding $\ell$.
Put $Z_i=Z$ and define $Z_j\subset V\times\A^1_s$ by replacing
$\Delta_i$ with $\Delta_j$ in the construction of $Z$.
In the proof of Proposition~\ref{prop:jacobian}, we construct
an isomorphism over $X\times\A^1_s$
\[
 \Psi^\circ\colon (V\times\A^1_s)\setminus Z_i
       \xrightarrow{\sim}(V\times\A^1_s)\setminus Z_j
\]
whose restriction at $s=0$ is $\Psi_0^\circ$.
We compare $\widetilde\beta_i$ with
$(\Psi^\circ)^*\widetilde\beta_j$ to show that
\[
 (\Psi_0^\circ)^*(\widetilde\beta_j|_{s=0})
     =\widetilde\beta_i|_{s=0}
     \quad\text{in }\CH^{n+1}(M_i,1)_{\QQ}.
\]

To compare $m_i^*\theta$ and $(\Psi_0^\circ)^*m_j^*\theta$,
we use an $\A^1$-homotopy over $X$ from $D\Phi(0)\cdot m_i$
to $m_j\circ\Psi_0^\circ$, where $D\Phi(0)$ acts by
postcomposition. We use homotopy invariance to reduce the
comparison to the action of the constant matrix $D\Phi(0)$
on $\theta$ described by \eqref{eq:theta-determinant}.

We now return to the family $a$ given by $a_t=(f,u+th)$.
In Lemma~\ref{lem:collision} we compute the residue of
$\eta_{\theta_{\CC(t)}}(a_\xi)$ at $t=0$ using the normal cone
of $\Delta_a^{-1}(0)$ in $X\times X\times\A^1$.
We determine the multiplicities of the components over the
two off-diagonal zeros $(P,Q,0)$ and $(Q,P,0)$ and use the
class constructed from the relative differential of $a$ to
cancel the contribution of the diagonal to the boundary.

Let $\lambda,\mu\in\CC^\times$. An automorphism
$\Phi\in\Aut_{\CC}(\A^N)$ carries $a_\lambda(X)$ onto
$a_\mu(X)$ if and only if
\[
 a_\mu=\Phi\circ a_\lambda\circ\sigma
       \quad\text{for some }\sigma\in\Aut_{\CC}(X).
\]
Using the finiteness of $\Aut_{\CC}(X)$
(Lemma~\ref{lem:finite-aut}), we choose a countable algebraically
closed subfield $\Bbbk\subset\CC$ and a smooth affine model $X_\Bbbk$
of $X$ over $\Bbbk$ such that $P,Q$, the family $a$, and all
automorphisms of $X$ are defined over $\Bbbk$.
Here and in Section~\ref{sec:collision}, we write
$X_F=X_\Bbbk\times_\Bbbk F$ for any field extension $F/\Bbbk$.
For $c\in F$, we use $a_c$ for the fiber at $t=c$ over $F$
and for its base changes to larger fields.

In Proposition~\ref{prop:comparison} we prove that $a_\lambda(X)$
and $a_\mu(X)$ are inequivalent whenever $\lambda$ and $\mu$
are algebraically independent over $\Bbbk$. For such $\lambda,\mu$,
put $L=\Bbbk(\lambda)$ and $K=L(\mu)$. Let $a_L$ be the base change
to $L$ of the chosen $\Bbbk$-model of $a$. The isomorphism
$L(t)\xrightarrow{\sim}K$, $t\mapsto\mu$, identifies the
generic fiber of $a_L$ with
$a_\mu\colon X_K\hookrightarrow\A^N_K$. For each
$\sigma\in\Aut_{\CC}(X)$, let $b\colon X_L\hookrightarrow\A^N_L$
be the embedding whose base change to $\CC$ is
$a_\lambda\circ\sigma$. We compare $a_\mu$ with $b_K$ over $K$.

Let $\mathcal U_\Bbbk$ and $W_\Bbbk$ be the schemes of
Proposition~\ref{prop:determinant} for $X_\Bbbk$. Choose a class
$\vartheta\in\CH^{n+1}(\mathcal U_\Bbbk,1)_{\QQ}$ with
$\partial_{W_\Bbbk}\vartheta=[W_\Bbbk]$. For $F=L,K$, write
$\vartheta_F$ for its pullback to $\mathcal U_F$.
The class $\eta_{\vartheta_K}(b_K)$ is the pullback of
$\eta_{\vartheta_L}(b)$ and has zero residue at $t=0$.
We compare this residue in $\CH_0(X_L)_{\QQ}$ with that of
$\eta_{\vartheta_K}(a_\mu)$, given by \eqref{eq:residue} over $L$.

We must rule out \eqref{eq:equivalence} even when the
coefficients of $\Phi$ do not all lie in $K$.
If \eqref{eq:equivalence} holds over $\CC$ for the $\sigma$
used to define $b$,
we find a finite Galois extension $K'/K$ and
an automorphism $\Phi'$ of $\A^N_{K'}$ satisfying
\[
 (a_\mu)_{K'}=\Phi'\circ b_{K'}.
\]

To compare $\eta_{\vartheta_K}(a_\mu)$ and
$\eta_{\vartheta_K}(b_K)$ in $\CH^{n+1}(X_K,1)_{\QQ}$,
we use the transformation formula \eqref{eq:jacobian} over
$K'$ and the norm
\[
 v=N_{K'/K}\bigl(J(\Phi')^{-1}\bigr)\in K^\times.
\]
In the proof of Proposition~\ref{prop:comparison}, we show
that \eqref{eq:equivalence} would imply
\[
 [P]+[Q]=\frac{\operatorname{ord}_{t=0}(v)}{[K':K]}\,s_n(T_X)
                  \quad\text{in }\CH_0(X)_{\QQ}.
\]
To obtain this equality, we take residues at $t=0$ on both
sides of \eqref{eq:norm} and then extend scalars from $L$ to
$\CC$. This explains why we choose $P$ and $Q$ so that
\eqref{eq:choice-pair} holds.

For each $\lambda\in\CC^\times$, let $E_\lambda$ be the set
of all $\mu\in\CC^\times$ for which $a_\mu(X)$ is equivalent
to $a_\lambda(X)$. To prove that each $E_\lambda$ is at most
countable (Theorem~\ref{thm:continuum}), we combine
Proposition~\ref{prop:comparison} with the fact that every
uncountable subset of $\CC^\times$ contains two elements
algebraically independent over the countable field $\Bbbk$.

\subsection*{Notation and conventions}
A variety is an integral separated scheme of finite type over a field.
Embeddings are closed immersions. For a field extension $L/F$,
we write $Y_L$ for the base change of an $F$-scheme $Y$ to $L$.
We use the same subscript for morphisms, points, and cycle classes
to denote base change.

\smallskip
\noindent\emph{Vector bundles.}
For a vector bundle $\mathcal E$ on a scheme $Y$ we write
\[
 \operatorname{Tot}(\mathcal E)
   =\Spec_Y\bigl(\operatorname{Sym}_{\OO_Y}(\mathcal E^\vee)\bigr)
\]
for its total space.

For a smooth $F$-variety $Y$, we write
$T_Y=(\Omega^1_{Y/F})^\vee$ for its tangent bundle and
$T_yY$ for the fiber of $T_Y$ at $y\in Y$, a vector space
over the residue field $\kappa(y)$.

\smallskip
\noindent\emph{Jacobian determinant.}
Let $z_1,\ldots,z_N$ be the standard coordinates on $\A^N_F$.
For $\Phi=(\Phi_1,\ldots,\Phi_N)\in\Aut_F(\A^N_F)$, we write
\[
 D\Phi=\left(\frac{\partial\Phi_i}{\partial z_j}\right)_{1\le i,j\le N},
 \qquad J(\Phi)=\det D\Phi
\]
for the Jacobian matrix and the Jacobian determinant of $\Phi$,
respectively.

\smallskip
\noindent\emph{Normal cones.}
Let $D\hookrightarrow Y$ be a closed immersion with ideal
sheaf $\mathcal I$. We write
\[
 C_D Y=\Spec_D\left(\bigoplus_{r\geq0}
                     \mathcal I^r/\mathcal I^{r+1}\right)
\]
for the normal cone of $D$ in $Y$. If the immersion is regular,
we write $\cN_{D/Y}=(\mathcal I/\mathcal I^2)^\vee$ for its
normal bundle and identify $C_D Y$ with
$\operatorname{Tot}(\cN_{D/Y})$.

\smallskip
\noindent\emph{Chow groups.}
We write $\CH^p(Y,q)$ for Bloch's higher Chow groups and
$\CH^p(Y)=\CH^p(Y,0)$. We denote the group of zero-cycles modulo
rational equivalence by $\CH_0(Y)$. If $Y$ is equidimensional of
dimension $d$, then $\CH_0(Y)=\CH^d(Y)$. We write $[Y]$ for the
fundamental cycle of $Y$ or its class in $\CH^0(Y)$.
For an abelian group $A$, put $A_{\QQ}=A\otimes_{\ZZ}\QQ$.
The subscript $\QQ$ indicates rational coefficients. We use
integral coefficients otherwise, except in Section~\ref{sec:cycle}.

\smallskip
\noindent\emph{Localization and residues.}
Let $Y$ be a smooth quasi-projective variety over a field $F$
of characteristic zero. For a closed subscheme $D\subset Y$ of
pure codimension $c$ we denote the boundary map in Bloch's
localization sequence by
\[
 \partial_D\colon\CH^p(Y\setminus D,1)\longrightarrow\CH^{p-c}(D).
\]
This map commutes with flat pullback. We identify the Chow groups
of $D$ and $D_{\mathrm{red}}$ via the pushforward along the
inclusion. The multiplicities in $[D]$ are the lengths of the
local rings of $D$ at its generic points.

For $u\in\Gamma(Y,\OO_Y^\times)$ we write $\{u\}$ for its class
under the identification
$\Gamma(Y,\OO_Y^\times)\simeq\CH^1(Y,1)$
\cite[Corollary~4.2 and Theorem~19.1]{MVW}.
In particular, $\{uv\}=\{u\}+\{v\}$ for units $u,v$.
We use the same notation for the pullback of a unit class from
the ground field.

Let $t$ be the coordinate on $\A^1_F$. For an open neighborhood
$V$ of $0$ in $\A^1_F$, we write $\partial_{t=0}$ for the
boundary map
\[
 \CH^p\bigl(Y\times_F(V\setminus\{0\}),1\bigr)
         \longrightarrow\CH^{p-1}(Y)
\]
for the closed fiber $Y\times_F\{0\}$ in $Y\times_F V$.
We fix the sign of the boundary maps in Bloch's localization
sequence by requiring that the class $\{t\}\in\CH^1(\Gm{F},1)$
satisfy
\[
 \partial_{t=0}\{t\}=1\quad\text{in }\CH^0(\Spec F)=\ZZ.
\]

Let $\pi_1$ and $\pi_2$ be the projections of
$Y\times_F\Gm{F}$ onto $Y$ and $\Gm{F}$, respectively.
For every $b\in\CH^{p-1}(Y)$ we have
\[
 \partial_{t=0}\bigl(\pi_1^*b\cdot\pi_2^*\{t\}\bigr)=b.
\]

The residue map
\[
 \partial_{t=0}\colon\CH^p(Y_{F(t)},1)\longrightarrow\CH^{p-1}(Y)
\]
is the direct limit of the boundary maps for the closed
immersions $Y\times_F\{0\}\hookrightarrow Y\times_F V$,
where $V$ ranges over the open neighborhoods of $0$ in
$\A^1_F$. The transition maps are given by restriction to
smaller neighborhoods.

\section{A higher Chow class associated with an embedding}\label{sec:cycle}

Throughout this section, let $\Bbbk$ be a field of characteristic
zero and let $X$ be a smooth geometrically integral affine
$\Bbbk$-variety of dimension $n\geq1$. Set $N=2n+1$.
We use the standard coordinates on $\A^N_\Bbbk$ to identify
$T_{\A^N_\Bbbk}$ with $\OO_{\A^N_\Bbbk}^{\oplus N}$.
We take all Chow groups in this section with rational coefficients
and omit the subscript $\QQ$.

\subsection{Localization along the determinantal locus}

Let $Y$ be a smooth quasi-projective $\Bbbk$-variety and let
$D\subset Y$ be a closed subscheme of pure codimension $n+1$.
Let $D_1,\ldots,D_r$ be the irreducible components of $D$,
each with its reduced structure. In codimension zero, Bloch's
simplicial cycle group is constant, with one generator for
each $D_i$. Hence $[D_1],\ldots,[D_r]$ form a basis of
$\CH^0(D)$ and $\CH^0(D,1)=0$. The localization sequence
\cite[Properties~17.4(2)]{MVW} therefore gives
\begin{equation}\label{eq:localization}
 0\longrightarrow\CH^{n+1}(Y,1)\longrightarrow\CH^{n+1}(Y\setminus D,1)
 \xrightarrow{\partial_D}\CH^0(D)\longrightarrow\CH^{n+1}(Y).
\end{equation}

\begin{lemma}\label{lem:transverse}
Let $g\colon Y'\to Y$ be a morphism of smooth quasi-projective
$\Bbbk$-varieties.
Let $D\subset Y$ be a closed subscheme and put
$D'=Y'\times_Y D$. Suppose that $D$ and $D'$ have pure
codimension $n+1$ in $Y$ and $Y'$, respectively.
Assume that $D$ is smooth over $\Bbbk$ at $g(\zeta)$ for every
generic point $\zeta$ of $D'$. Let
$g^\circ\colon Y'\setminus D'\to Y\setminus D$
be the restriction of $g$. If $\alpha\in\CH^{n+1}(Y\setminus D,1)$
satisfies $\partial_D\alpha=[D]$, then
\begin{equation}\label{eq:transverse}
   \partial_{D'}((g^\circ)^*\alpha)=[D']\quad\text{in }\CH^0(D').
\end{equation}
\end{lemma}

\begin{proof}
Fix a generic point $\zeta$ of $D'$ and put $y=g(\zeta)$.
Since $Y$ and $D$ are smooth over $\Bbbk$ at $y$, there exist
an open neighborhood $V$ of $y$ in $Y$ and a smooth morphism
$p\colon V\to\A^{n+1}_\Bbbk$ such that $C=D\cap V$ is the
scheme-theoretic fiber of $p$ over $0$.

Put $V'=g^{-1}(V)$. The morphism
\[
 h=p\circ(g|_{V'})\colon V'\longrightarrow\A^{n+1}_\Bbbk
\]
has scheme-theoretic fiber $D'\cap V'$ over $0$.
Since $D'$ has pure codimension $n+1$ in $Y'$ and $\zeta$ is
a generic point of $D'$, the regular local rings
$\OO_{\A^{n+1}_\Bbbk,0}$ and $\OO_{V',\zeta}$ both have
dimension $n+1$, and $\dim\OO_{D',\zeta}=0$.
By the miracle flatness criterion, $h$ is flat at $\zeta$.
After shrinking $V'$ around $\zeta$, we may assume that $h$
is flat. Put $C'=D'\cap V'$.

Since $\CH^{n+1}(\A^{n+1}_\Bbbk)=0$, \eqref{eq:localization} gives a
class $\gamma\in\CH^{n+1}(\A^{n+1}_\Bbbk\setminus\{0\},1)$ with
$\partial_{\{0\}}\gamma=[0]$. Write $p^\circ$ and $h^\circ$
for the restrictions of $p$ and $h$ over
$\A^{n+1}_\Bbbk\setminus\{0\}$. The boundary maps commute with
flat pullback along $p$, $h$ and the open immersion
$V\hookrightarrow Y$. Hence
\[
 \partial_C(\alpha|_{V\setminus C})
   =\partial_C((p^\circ)^*\gamma)=[C],
 \qquad
 \partial_{C'}((h^\circ)^*\gamma)=[C'].
\]

It follows from \eqref{eq:localization} that
$\alpha|_{V\setminus C}-(p^\circ)^*\gamma$ extends to a class
$\delta\in\CH^{n+1}(V,1)$.
Pulling $\delta$ back along $g|_{V'}\colon V'\to V$ and
restricting to $V'\setminus C'$ gives
\[
 \bigl((g|_{V'})^*\delta\bigr)|_{V'\setminus C'}
   =\bigl((g^\circ)^*\alpha\bigr)|_{V'\setminus C'}
      -(h^\circ)^*\gamma.
\]
The left-hand side has zero boundary along $C'$. Since the
boundary maps commute with restriction to open subschemes,
we obtain
\[
 \bigl(\partial_{D'}((g^\circ)^*\alpha)\bigr)|_{C'}
   =[C']=[D']|_{C'}\quad\text{in }\CH^0(C').
\]
Thus the component with generic point $\zeta$ occurs on both
sides of \eqref{eq:transverse} with multiplicity equal to the
length of $\OO_{D',\zeta}$. This proves the lemma, since
$\zeta$ was arbitrary and the component classes form a basis
of $\CH^0(D')$.
\end{proof}

\begin{proposition}\label{prop:determinant}
Let $\mathcal H$ be the total space of the vector bundle
$\mathcal{H}\!om_X(T_X\oplus\OO_X,\OO_X^{\oplus N})$.
Let $W\subset\mathcal H$ be the closed subscheme of maps of rank
at most $n$, defined by the maximal minors of the universal
homomorphism. Put $\mathcal U=\mathcal H\setminus W$ and let
$\pi\colon\mathcal U\to X$ be the projection.
There exists a class
\begin{equation}\label{eq:theta}
  \theta\in\CH^{n+1}(\mathcal U,1)
              \qquad\text{such that}\qquad \partial_W\theta=[W].
\end{equation}
If $\theta$ and $\theta'$ both satisfy \eqref{eq:theta}, then
$\theta'-\theta=\pi^*\alpha$ for a unique $\alpha\in\CH^{n+1}(X,1)$.

Let $s_n(T_X)\in\CH^n(X)$ be the top Segre class of the
tangent bundle, that is, the codimension $n$ component of
$c(T_X)^{-1}$. Let $\mathrm{GL}_N(\Bbbk)$ act on $\mathcal U$
by postcomposition. For every $\theta$ satisfying \eqref{eq:theta}
and every $G\in\mathrm{GL}_N(\Bbbk)$, we have
\begin{equation}\label{eq:theta-determinant}
 G^*\theta-\theta=\pi^*s_n(T_X)\cdot\{\det G\}
              \quad\text{in }\CH^{n+1}(\mathcal U,1).
\end{equation}
In particular, the difference $G^*\theta-\theta$ is independent
of the choice of $\theta$.
\end{proposition}

\begin{proof}
Locally on $X$, the scheme $W$ is the product of an open subset
of $X$ with the determinantal variety of $N\times(n+1)$ matrices
of rank at most $n$. Thus $W$ is integral of codimension $N-n=n+1$ in
$\mathcal H$ and is smooth at every point where the
corresponding matrix has rank $n$.

Homotopy invariance for the vector bundle projection
$\mathcal H\to X$ identifies $\CH^{n+1}(\mathcal H,q)$ with
$\CH^{n+1}(X,q)$ for $q=0,1$. For $q=0$, both groups vanish
since $\dim X=n$. For $q=1$, pullback along this projection
followed by restriction to $\mathcal U$ is $\pi^*$.
Thus the localization sequence \eqref{eq:localization} for
$W\subset\mathcal H$ takes the form
\[
 0\longrightarrow\CH^{n+1}(X,1)\xrightarrow{\pi^*}
 \CH^{n+1}(\mathcal U,1)\xrightarrow{\partial_W}
 \CH^0(W)\longrightarrow0.
\]
Hence $[W]$ lifts to a class $\theta$ as in \eqref{eq:theta},
and any two lifts differ by $\pi^*\alpha$ for a unique
$\alpha\in\CH^{n+1}(X,1)$.

Fix any $\theta$ satisfying \eqref{eq:theta}. Let $z$ be the
pullback of the standard coordinate on $\A^1_\Bbbk$ along the
second projection $\mathcal U\times_\Bbbk\A^1_\Bbbk\to\A^1_\Bbbk$.
For $d(z)=\operatorname{diag}(z,1,\ldots,1)$, consider the morphism
\[
 g\colon\mathcal U\times_\Bbbk\A^1_\Bbbk\longrightarrow\mathcal H,
 \qquad (H,z)\longmapsto d(z)\circ H.
\]
Let $\mathcal Q$ be the rank $n$ quotient bundle on $\mathcal U$
defined by the universal injection
\[
 0\longrightarrow\pi^*(T_X\oplus\OO_X)
 \longrightarrow\OO_{\mathcal U}^{\oplus N}
 \longrightarrow\mathcal Q\longrightarrow0.
\]
Let $C\subset\mathcal U$ be the zero scheme of the image in
$\mathcal Q$ of the first standard basis vector of $\Bbbk^N$.
We claim that
$g^{-1}(W)=C\times_\Bbbk\{0\}$ scheme-theoretically.

Work locally on $X$ with a trivialization of $T_X\oplus\OO_X$.
Write $H$ for the matrix of the universal injection in this
trivialization.
Cover $\mathcal U$ by the nonvanishing loci of the maximal
minors of $H$. If the chosen minor omits the first row, it is
unchanged by multiplication by $d(z)$, and the first basis
vector does not lie in the image of $H$. Thus $g^{-1}(W)$ and
$C\times_\Bbbk\{0\}$ are both empty over this chart. Otherwise, permute the
rows other than the first so that the top $(n+1)\times(n+1)$
block $R$ is invertible. Write
\[
              H=\begin{pmatrix}I_{n+1}\\ A\end{pmatrix}R.
\]
The entries of $A$ and $R$ are coordinates on this chart over $X$.
In these coordinates the quotient map to $\mathcal Q$ is
$(u,v)\mapsto v-Au$ with respect to the decomposition
$\OO^{\oplus N}=\OO^{\oplus(n+1)}\oplus\OO^{\oplus n}$.
Thus the entries of the first column of $A$ cut out $C$,
so $C$ is smooth of codimension $n$ in $\mathcal U$.

Right multiplication by $R^{-1}$ preserves the ideal of
maximal minors of $d(z)H$. The first column of $d(z)HR^{-1}$
has entries $z,0,\ldots,0,A_{11},\ldots,A_{n1}$.
Expansion along this column shows that every maximal minor
belongs to $(z,A_{11},\ldots,A_{n1})$.
Conversely, the first $n+1$ rows of $d(z)HR^{-1}$ form a
diagonal matrix with determinant $z$. For $1\leq i\leq n$,
the submatrix formed by rows $2,\ldots,n+1$ followed by
row $n+1+i$ has determinant $(-1)^n A_{i1}$.
Thus the maximal minors of $d(z)H$ generate the ideal
$(z,A_{11},\ldots,A_{n1})$. This proves that
$g^{-1}(W)=C\times_\Bbbk\{0\}$ scheme-theoretically.
The section of $\mathcal Q$ defining $C$ is regular. Since
$c(\mathcal Q)=\pi^*c(T_X)^{-1}$, we obtain
\[
              [C]=c_n(\mathcal Q)=\pi^*s_n(T_X)
                      \quad\text{in }\CH^n(\mathcal U).
\]

Put $D=C\times_\Bbbk\{0\}$. Since $g^{-1}(W)=D$, the morphism
$g$ restricts to
\[
 g^\circ\colon(\mathcal U\times_\Bbbk\A^1_\Bbbk)\setminus D
       \longrightarrow\mathcal U,\qquad
 (H,z)\longmapsto d(z)\circ H.
\]
The scheme $D$ has codimension $n+1$ in
$\mathcal U\times_\Bbbk\A^1_\Bbbk$, and $g$ maps $D$ into the
smooth locus of $W$ consisting of maps of rank $n$.
Lemma~\ref{lem:transverse} gives
$\partial_D((g^\circ)^*\theta)=[D]$.

Write $\delta=g^\circ|_{\mathcal U\times_\Bbbk\Gm{\Bbbk}}$ and let
$p\colon\mathcal U\times_\Bbbk\Gm{\Bbbk}\to\mathcal U$ be the first
projection. The localization sequences for
$D\subset\mathcal U\times_\Bbbk\{0\}\subset\mathcal U\times_\Bbbk\A^1_\Bbbk$
identify $\partial_{z=0}(\delta^*\theta)$ with the pushforward
of $[D]$ to $\mathcal U\times_\Bbbk\{0\}$
\cite[Properties~17.4(2)]{MVW}. Since $p^*\theta$ extends
to $\mathcal U\times_\Bbbk\A^1_\Bbbk$, we obtain
\[
        \partial_{z=0}(\delta^*\theta-p^*\theta)=[C]=\pi^*s_n(T_X).
\]

Let $i_1$ be the section of $p$ given by $z=1$. The splitting
of the localization sequence at $z=0$
\cite[Example~23.1, (23.1.1)]{MVW} gives an isomorphism
\[
 (i_1^*,\partial_{z=0})\colon
 \CH^{n+1}(\mathcal U\times_\Bbbk\Gm{\Bbbk},1)
 \xrightarrow{\ \sim\ }\CH^{n+1}(\mathcal U,1)\oplus\CH^n(\mathcal U)
\]
with inverse $(b,c)\mapsto p^*b+p^*c\cdot\{z\}$. Indeed,
$i_1^*\{z\}=0$ and $\partial_{z=0}(p^*c\cdot\{z\})=c$.
Since $\delta\circ i_1=p\circ i_1=\operatorname{id}_{\mathcal U}$,
we have
\begin{equation}\label{eq:diagonal-action}
       \delta^*\theta-p^*\theta=p^*\pi^*s_n(T_X)\cdot\{z\}.
\end{equation}

For distinct $r,s\in\{1,\ldots,N\}$, let $E_{rs}$ be the matrix
unit in position $(r,s)$. For $c\in \Bbbk$, the morphism
\[
 \mathcal U\times_\Bbbk\A^1_\Bbbk\longrightarrow\mathcal U,\qquad
 (H,t)\longmapsto (I_N+tcE_{rs})\circ H
\]
is a homotopy from the identity to postcomposition by $I_N+cE_{rs}$.
Homotopy invariance implies that each elementary matrix acts
trivially on $\CH^{n+1}(\mathcal U,1)$.
These matrices generate $\mathrm{SL}_N(\Bbbk)$, so writing
$G=d(\det G)G_0$ with $G_0\in\mathrm{SL}_N(\Bbbk)$ gives
$G^*=d(\det G)^*$. Pulling back \eqref{eq:diagonal-action}
along the section $H\mapsto(H,\det G)$ of $p$ proves
\eqref{eq:theta-determinant}.
\end{proof}

For the rest of this section we retain the notation of
Proposition~\ref{prop:determinant} and fix a class $\theta$ satisfying
\eqref{eq:theta}. For every field extension $L/\Bbbk$, flat pullback
commutes with localization and with Chern classes. Hence
$\partial_{W_L}\theta_L=[W_L]$ and $s_n(T_{X_L})=(s_n(T_X))_L$.
Applying Proposition~\ref{prop:determinant} over $L$ gives
\eqref{eq:theta-determinant} for $\theta_L$ and every
$G\in\mathrm{GL}_N(L)$.

\subsection{The difference map and deformation to the normal cone}\label{subsec:deformation}
Throughout this subsection let $S=\Spec \Bbbk$ or $S=\A^1_\Bbbk$.
Write
\[
 X_S=X\times_\Bbbk S,\qquad \A^N_S=\A^N_\Bbbk\times_\Bbbk S,
\]
and let $\xi_S$ be the generic point of $S$. For $S$-schemes
and $S$-morphisms, the subscript $\xi_S$ denotes base change
along $\Spec\kappa(\xi_S)\to S$. Consider a finite unramified
$S$-morphism
\begin{equation}\label{eq:relative-morphism}
                  a\colon X_S\longrightarrow\A^N_S
\end{equation}
whose generic fiber $a_{\xi_S}$ is a closed immersion.
For a field extension $K/\Bbbk$ and $b\in S(K)$, write
$a_b\colon X_K\to\A^N_K$ for the base change of $a$ along
$b\colon\Spec K\to S$. Thus $a(x,b)=(a_b(x),b)$ for $x\in X(K)$.

Let $I\subset\A^N_S$ be the scheme-theoretic image of $a$.
Since $X_S$ is integral and $a$ is finite, $I$ is integral
of dimension $n+\dim S$, hence of codimension $n+1$.
For $q=0,1$, the group $\CH^{n+1}(\Spec \Bbbk,q)$ vanishes
since $q<n+1$. For either choice of $S$, the scheme $\A^N_S$
is an affine space over $\Bbbk$. Homotopy invariance therefore gives
\[
 \CH^{n+1}(\A^N_S,1)=\CH^{n+1}(\A^N_S)=0.
\]
It follows from \eqref{eq:localization} that $\partial_I$ is
an isomorphism. Let $\beta$ be the unique class satisfying
\begin{equation}\label{eq:image-class}
 \beta\in\CH^{n+1}(\A^N_S\setminus I,1),
 \qquad \partial_I\beta=[I].
\end{equation}

Put $V=X_S\times_\Bbbk\A^N_\Bbbk$. Let $\A^1_{\Bbbk,s}$ be the affine line
with coordinate $s$ and identify $\Gm{\Bbbk}$ with the open subset
$\A^1_{\Bbbk,s}\setminus\{0\}$. Define the $S$-morphism
\begin{equation}\label{eq:deformation-map}
 F\colon V\times_\Bbbk\A^1_{\Bbbk,s}\longrightarrow\A^N_S,\qquad
 (x,b,w,s)\longmapsto(a_b(x)+sw,b).
\end{equation}
Let $F^\times$ be the restriction of $F$ to $V\times_\Bbbk\Gm{\Bbbk}$
and let $Z$ be the scheme-theoretic closure of
$(F^\times)^{-1}(I)$ in $V\times_\Bbbk\A^1_{\Bbbk,s}$.

For $c\in \Bbbk$, denote the inclusion of the fiber at $s=c$ by
\begin{equation}\label{eq:fiber-inclusion}
 \iota_c\colon V\hookrightarrow V\times_\Bbbk\A^1_{\Bbbk,s},\qquad
                      v\longmapsto(v,c).
\end{equation}
Put $F_c=F\circ\iota_c$ and $Z_c=\iota_c^{-1}(Z)$.
For a class $\alpha$ on $(V\times_\Bbbk\A^1_{\Bbbk,s})\setminus Z$,
write $\alpha|_{s=c}$ for its pullback along the restriction
of $\iota_c$ to $V\setminus Z_c$.

The morphism $F_1$ is smooth, since it is the composite of
the automorphism $(x,b,w)\mapsto(x,b,w+a_b(x))$ of $V$ and
the smooth projection $(x,b,w)\mapsto(w,b)$ to $\A^N_S$.
Over $s\ne0$, the scheme $Z$ agrees with $(F^\times)^{-1}(I)$.
In particular, $Z_1=F_1^{-1}(I)$ as closed subschemes of $V$.
Thus $F_1$ restricts to
\[
 F_1^\circ\colon V\setminus Z_1\longrightarrow\A^N_S\setminus I.
\]

\begin{lemma}\label{lem:normalization}
Let $S=\Spec \Bbbk$ or $S=\A^1_\Bbbk$, and let $a\colon X_S\to\A^N_S$
be a finite unramified $S$-morphism as in \eqref{eq:relative-morphism}.
Assume that $a_{\xi_S}$ is a closed immersion. Let $I$ be the
scheme-theoretic image of $a$. For $F$ as in
\eqref{eq:deformation-map}, let $Z$ be the scheme-theoretic
closure of $(F^\times)^{-1}(I)$ in $V\times_\Bbbk\A^1_{\Bbbk,s}$.
Then $Z$ is integral of codimension $n+1$ and flat over
$\A^1_{\Bbbk,s}$. For the class $\beta$ of \eqref{eq:image-class},
there is a unique class
\[
  \widetilde\beta\in
  \CH^{n+1}\bigl((V\times_\Bbbk\A^1_{\Bbbk,s})\setminus Z,1\bigr)
\]
satisfying
\begin{equation}\label{eq:normalization}
       \partial_Z\widetilde\beta=[Z],\qquad
       \widetilde\beta|_{s=1}=(F_1^\circ)^*\beta.
\end{equation}
The formation of $\beta$ and $\widetilde\beta$ commutes with
extensions of $\Bbbk$ and with restriction to the generic point of $S$.
\end{lemma}

\begin{proof}
The change of variables
\[
 (x,b,w,s)\longmapsto (x,(a_b(x)+sw,b),s)
\]
identifies $(F^\times)^{-1}(I)$ with $X\times_\Bbbk I\times_\Bbbk\Gm{\Bbbk}$.
Since $X$ is geometrically integral and $I$ is integral,
this product is integral. Its closure $Z$ is therefore integral
of codimension $n+1$. The projection $Z\to\A^1_{\Bbbk,s}$ is flat
since it is a dominant morphism from an integral scheme to a
smooth curve.

Since $\CH^{n+1}(V\times_\Bbbk\A^1_{\Bbbk,s})\simeq\CH^{n+1}(X)=0$,
we may choose a class $\alpha$ with $\partial_Z\alpha=[Z]$
using \eqref{eq:localization}. At $s=1$ the same change of
variables gives an isomorphism
\[
 Z_1\xrightarrow{\ \sim\ } X\times_\Bbbk I,\qquad
 (x,b,w)\longmapsto(x,(a_b(x)+w,b)).
\]
The variety $I$ is smooth at its generic point since $\Bbbk$ has
characteristic zero. Thus $Z$ is smooth at the generic point
of $Z_1$. Applying Lemma~\ref{lem:transverse} to $\iota_1$ and
using the compatibility of the boundary map with flat pullback
along $F_1$, we obtain
\[
 \partial_{Z_1}(\alpha|_{s=1})=[Z_1]
             =\partial_{Z_1}((F_1^\circ)^*\beta).
\]

Let $p\colon V\times_\Bbbk\A^1_{\Bbbk,s}\to V$ be the projection
and let $p^\circ$ be its restriction to the complement of $Z$.
Homotopy invariance gives an isomorphism
\[
 p^*\colon\CH^{n+1}(V,1)\xrightarrow{\ \sim\ }
 \CH^{n+1}(V\times_\Bbbk\A^1_{\Bbbk,s},1).
\]
By \eqref{eq:localization} for $Z$, restriction to the complement
of $Z$ identifies the group on the right with $\ker\partial_Z$.
Thus every class with boundary $[Z]$ can be written uniquely as
\[
 \alpha-(p^\circ)^*u,\qquad u\in\CH^{n+1}(V,1).
\]

Since $p\circ\iota_1=\operatorname{id}_V$, this class satisfies
\eqref{eq:normalization} if and only if
\[
 u|_{V\setminus Z_1}=\alpha|_{s=1}-(F_1^\circ)^*\beta.
\]
The right-hand side lies in $\ker\partial_{Z_1}$.
By \eqref{eq:localization} for $Z_1\subset V$, there is a unique
such $u$. Hence $\widetilde\beta=\alpha-(p^\circ)^*u$ is the
unique class satisfying \eqref{eq:normalization}.

Extension of the ground field and passage to the generic fiber
over $S$ are flat base changes, so both commute with the
formation of $I$ and $Z$. In either case, the pullbacks of
$\beta$ and $\widetilde\beta$ satisfy \eqref{eq:image-class}
and \eqref{eq:normalization}, which uniquely characterize
the classes associated with the base change of $a$.
\end{proof}

Let $\operatorname{pr}_X\colon X_S\to X$ be the projection.
Since $a$ is unramified, the relative differentials of its
coordinate functions generate $\Omega^1_{X_S/S}$. This sheaf
is locally free of rank $n$, so the surjection
$\OO_{X_S}^{\oplus N}\to\Omega^1_{X_S/S}$ splits locally.
Its dual is the differential of $a$ relative to $S$,
\[
 da\colon T_{X_S/S}=\operatorname{pr}_X^*T_X
                      \hookrightarrow\OO_{X_S}^{\oplus N}.
\]
The image of $da$ is a subbundle of rank $n$. Put
\[
 \mathcal T_a=\operatorname{Tot}(\im(da))
     \subset V=\operatorname{Tot}(\OO_{X_S}^{\oplus N}),
 \qquad M_a=V\setminus\mathcal T_a.
\]
Let $p_V\colon V\to X_S$ be the projection and
$\rho\colon M_a\to X_S$ its restriction.

Let $\mathbf w$ be the tautological section of
$p_V^*\OO_{X_S}^{\oplus N}$ on $V$. Its components are the
coordinates on the factor $\A^N_\Bbbk$ of $V=X_S\times_\Bbbk\A^N_\Bbbk$.
View $V$ as an $X$-scheme via $\operatorname{pr}_X\circ p_V$.
The homomorphism
\begin{equation}\label{eq:augmented-differential}
 p_V^*T_{X_S/S}\oplus\OO_V\longrightarrow\OO_V^{\oplus N},
 \qquad (v,c)\longmapsto (p_V^*da)(v)+c\mathbf w
\end{equation}
defines a morphism $\widetilde m_a\colon V\to\mathcal H$ over $X$.
For $K/\Bbbk$ a field extension and $(x,b,w)\in V(K)$, the fiber
of \eqref{eq:augmented-differential} at $(x,b,w)$ is the map
\[
 T_xX_K\oplus K\longrightarrow K^N,\qquad
 (v,c)\longmapsto d_xa_b(v)+cw,
\]
where we regard $x$ as a $K$-rational point of $X_K$.
This map is injective precisely when $w\notin d_xa_b(T_xX_K)$.
Let $m_a\colon M_a\to\mathcal U$ be the restriction of
$\widetilde m_a$.

\begin{lemma}\label{lem:tangent-boundary}
Let $a\colon X_S\to\A^N_S$ be a finite unramified $S$-morphism
as in \eqref{eq:relative-morphism} with $a_{\xi_S}$ a closed
immersion. Let $\mathcal T_a\subset V$ be the total space of the image
of $da$.
Let $m_a\colon V\setminus \mathcal T_a\to\mathcal U$ be the restriction
of the morphism defined by \eqref{eq:augmented-differential}.
For every $\theta$ satisfying \eqref{eq:theta}, we have
\begin{equation}\label{eq:tangent-boundary}
       \partial_{\mathcal T_a}(m_a^*\theta)=[\mathcal T_a]\quad\text{in }\CH^0(\mathcal T_a).
\end{equation}
\end{lemma}

\begin{proof}
Locally on $X_S$, choose trivializations of $T_{X_S/S}$ and
$\OO_{X_S}^{\oplus N}$ in which $da$ is the inclusion of the
first $n$ summands. Write $w'_1,\ldots,w'_N$ for the components
of $\mathbf w$ in this trivialization. The matrix of
\eqref{eq:augmented-differential} is
\begin{equation}\label{eq:augmented-matrix}
 \begin{pmatrix}
 I_n & (w'_1,\ldots,w'_n)^{\mathsf t} \\
 0   & (w'_{n+1},\ldots,w'_N)^{\mathsf t}
 \end{pmatrix}.
\end{equation}
The maximal minors of \eqref{eq:augmented-matrix} generate the ideal
$(w'_{n+1},\ldots,w'_N)$ of $\mathcal T_a$. Hence $\widetilde m_a^{-1}(W)=\mathcal T_a$
scheme-theoretically, and $\mathcal T_a$ has codimension $n+1$ in $V$.
At each point of $\mathcal T_a$ the matrix in
\eqref{eq:augmented-matrix} has rank $n$. Hence
$\widetilde m_a(\mathcal T_a)$ lies in the smooth locus of $W$.
Applying Lemma~\ref{lem:transverse} to $\widetilde m_a$ and
$\theta$ gives \eqref{eq:tangent-boundary}.
\end{proof}

Put $T=X_S\times_S X_S=X\times_\Bbbk X\times_\Bbbk S$.
Define the difference map
\begin{equation}\label{eq:difference-map}
 \Delta_a\colon T\longrightarrow\A^N_\Bbbk,\qquad
 (x,x',b)\longmapsto a_b(x')-a_b(x).
\end{equation}
On $T\times_\Bbbk\Gm{\Bbbk}$ consider the morphism
\begin{equation}\label{eq:scaled-difference}
 \frac{\Delta_a}{s}\colon
 T\times_\Bbbk\Gm{\Bbbk}\longrightarrow\A^N_\Bbbk,
 \qquad (x,x',b,s)\longmapsto\frac{a_b(x')-a_b(x)}{s}.
\end{equation}
Let $\Gamma$ be the scheme-theoretic closure of the graph of
\eqref{eq:scaled-difference} in $T\times_\Bbbk\A^N_\Bbbk\times_\Bbbk\A^1_{\Bbbk,s}$,
where $w=(w_1,\ldots,w_N)$ denotes the coordinate vector on
$\A^N_\Bbbk$. On this graph,
$F(x,b,w,s)=a(x',b)$ by \eqref{eq:deformation-map}.
The projection forgetting $x'$ therefore induces a morphism
$q\colon\Gamma\to Z$. Write $\Gamma_0$ for the fiber of $\Gamma$
at $s=0$ and $q_0\colon\Gamma_0\to Z_0$ for the restriction of $q$.

\begin{proposition}\label{prop:normal-cone}
Let $a\colon X_S\to\A^N_S$ be a finite unramified $S$-morphism
as in \eqref{eq:relative-morphism}. Assume that $a_{\xi_S}$ is
a closed immersion. Let $Z$ be the scheme of
Lemma~\ref{lem:normalization}. For the difference map
\eqref{eq:difference-map} on $T=X_S\times_S X_S$, let $\Gamma$
be the scheme-theoretic closure of the graph of
\eqref{eq:scaled-difference} in $T\times_\Bbbk\A^N_\Bbbk\times_\Bbbk\A^1_{\Bbbk,s}$.
Let $q\colon\Gamma\to Z$ be the projection forgetting $x'$,
and let $q_0\colon\Gamma_0\to Z_0$ be its restriction at $s=0$.
Then $\Gamma_0$ is the normal cone of $\Delta_a^{-1}(0)$ in $T$.
The morphism $q$ is finite and birational, and we have the
equality of cycles on $Z_0$
\begin{equation}\label{eq:cone-pushforward}
                         [Z_0]=(q_0)_*[\Gamma_0].
\end{equation}
The restriction of $q_0$ to the normal cone $C_{X_S}T$ of
the diagonal identifies this cone with the total space
$\mathcal T_a$ of the image of the relative differential $da$.
If every irreducible component of $Z_0$ has multiplicity one,
then the class $\widetilde\beta$ of \eqref{eq:normalization}
satisfies
\begin{equation}\label{eq:special-boundary}
 \partial_{Z_0}(\widetilde\beta|_{s=0})=[Z_0]
                 \quad\text{in }\CH^0(Z_0).
\end{equation}
\end{proposition}

\begin{proof}
Let $R$ be the coordinate ring of $T$, and let $\mathfrak a$
be the ideal generated by the components of $\Delta_a$.
By \eqref{eq:scaled-difference}, the coordinate ring of $\Gamma$
is the subalgebra $R[s,\mathfrak a/s]\subset R[s,s^{-1}]$.
The isomorphism
\begin{equation}\label{eq:cone-algebra}
 R[s,\mathfrak a/s]/(s)\xrightarrow{\ \sim\ }
 \bigoplus_{j\geq0}\mathfrak a^j/\mathfrak a^{j+1},\qquad
 f/s^j\longmapsto f\bmod\mathfrak a^{j+1}\quad(f\in\mathfrak a^j)
\end{equation}
identifies $\Gamma_0$ with $C_{\Delta_a^{-1}(0)}T$.

The equality $F(x,b,w,s)=a(x',b)$ holds on $\Gamma$.
Thus $\Gamma$ is a closed subscheme of the fiber product
\[
 (V\times_\Bbbk\A^1_{\Bbbk,s})\times_{\A^N_S}X_S
\]
formed using $F$ in \eqref{eq:deformation-map} and $a$ in
\eqref{eq:relative-morphism}. Since $a$ is finite, the projection
of this fiber product to $V\times_\Bbbk\A^1_{\Bbbk,s}$ is finite.
Hence $q$ is finite.

Since $a_{\xi_S}$ is a closed immersion with scheme-theoretic
image $I_{\xi_S}$, it induces an isomorphism
$\bar a_{\xi_S}\colon X_{\kappa(\xi_S)}\xrightarrow{\sim}I_{\xi_S}$.
On $T\times_\Bbbk\A^N_\Bbbk\times_\Bbbk\Gm{\Bbbk}$ the equation $sw=\Delta_a(x,x',b)$ defines the
graph of \eqref{eq:scaled-difference}. We therefore have a
Cartesian square
\[
\begin{tikzcd}
 \Gamma_{\xi_S}|_{s\ne0} \arrow[r] \arrow[d,"q_{\xi_S}|_{s\ne0}"'] &
 X_{\kappa(\xi_S)} \arrow[d,"\bar a_{\xi_S}","\sim"'] \\
 Z_{\xi_S}|_{s\ne0} \arrow[r] & I_{\xi_S}
\end{tikzcd}
\]
in which the upper horizontal map is projection to $x'$ and
the lower one is the restriction of $F_{\xi_S}$. Thus
$q_{\xi_S}|_{s\ne0}$ is an isomorphism. Since $\Gamma$ is the closure of a graph
isomorphic to $T\times_\Bbbk\Gm{\Bbbk}$, it is integral. The generic
points of $\Gamma$ and $Z$ lie over $\xi_S$ with $s\ne0$,
so $q$ induces an isomorphism of function fields.
Since $q$ is finite and birational, the pushforward of the
principal divisor of $s$ on $\Gamma$ is the principal divisor
of $s$ on $Z$. This gives \eqref{eq:cone-pushforward}.

The diagonal $X_S$ is open and closed in
$\Delta_a^{-1}(0)=X_S\times_{\A^N_S}X_S$
since $a$ is unramified and separated. The restriction of
$\Gamma_0$ to $X_S$ is therefore $C_{X_S}T$. Since $X_S\to S$ is
smooth, the diagonal $X_S\hookrightarrow T=X_S\times_S X_S$ is
a regular immersion. We have
\[
 C_{X_S}T\simeq\operatorname{Tot}(\cN_{X_S/T}),\qquad
 \cN_{X_S/T}\simeq T_{X_S/S}=\operatorname{pr}_X^*T_X,
\]
where $\cN_{X_S/T}\simeq T_{X_S/S}$ is induced by
$(v,v')\mapsto v'-v$ on $T_{X_S/S}\oplus T_{X_S/S}$.

Let $\mathcal J$ be the ideal sheaf of the diagonal and let
$p_1,p_2\colon T\to X_S$ be the projections. Write
$f_1,\ldots,f_N$ for the coordinate functions of $a$ over $S$.
By \eqref{eq:cone-algebra}, the restriction of $q_0$ to
$C_{X_S}T$ pulls the $j$th coordinate function $w_j$ on $V$
back to the linear function on $C_{X_S}T$ represented by
\[
        (p_2^*f_j-p_1^*f_j)\bmod\mathcal J^2
               \quad\text{in }\mathcal J/\mathcal J^2.
\]
Under the canonical isomorphism
$\mathcal J/\mathcal J^2\simeq\Omega^1_{X_S/S}$, this class
corresponds to the relative differential $df_j$. Thus
$q_0|_{C_{X_S}T}$ is induced by $da$ and identifies
$C_{X_S}T$ with $\mathcal T_a$.

The fiber $Z_0$ is an effective Cartier divisor on $Z$, so it
has pure codimension $n+1$ in $V$. Suppose that every component
of $Z_0$ has multiplicity one. At each generic point $\zeta$
of $Z_0$, the local ring $\OO_{Z_0,\zeta}$ is a field.
Since $\Bbbk$ has characteristic zero, $Z_0$ is smooth over $\Bbbk$
at $\zeta$. The morphism $Z\to\A^1_{\Bbbk,s}$ is flat by
Lemma~\ref{lem:normalization} and has smooth fiber at $\zeta$.
It is therefore smooth at $\zeta$, so $Z$ is smooth over $\Bbbk$
at $\zeta$. Applying Lemma~\ref{lem:transverse} to $\iota_0$
in \eqref{eq:fiber-inclusion} and $\widetilde\beta$ in
\eqref{eq:normalization} gives \eqref{eq:special-boundary}.
\end{proof}

\subsection{The embedding class and the Jacobian determinant}

\begin{definition}\label{def:embedding-class}
Let $i\colon X\hookrightarrow\A^N_\Bbbk$ be a closed embedding and
let $\theta\in\CH^{n+1}(\mathcal U,1)$ satisfy \eqref{eq:theta}.
Denote by $\mathcal T_i\subset V=X\times_\Bbbk\A^N_\Bbbk$ the total
space of the image of $di\colon T_X\hookrightarrow\OO_X^{\oplus N}$.
Put $M_i=V\setminus\mathcal T_i$ and let $\rho\colon M_i\to X$
be the projection.

Apply the constructions of Section~\ref{subsec:deformation}
with $S=\Spec \Bbbk$ and $a=i$. Let $Z$ be the closed subscheme
of $V\times_\Bbbk\A^1_{\Bbbk,s}$ in Lemma~\ref{lem:normalization} and let
\[
 \widetilde\beta\in
 \CH^{n+1}\bigl((V\times_\Bbbk\A^1_{\Bbbk,s})\setminus Z,1\bigr)
\]
be the class characterized by \eqref{eq:normalization}.
As we verify below, $V\setminus Z_0=M_i$, so we may regard
$\widetilde\beta|_{s=0}$ as a class on $M_i$.
Let $m_i\colon M_i\to\mathcal U$ be the morphism of
Lemma~\ref{lem:tangent-boundary}. The \emph{class of the embedding}
$i$ for the choice of $\theta$ is the unique class
$\eta_\theta(i)\in\CH^{n+1}(X,1)$ satisfying
\begin{equation}\label{eq:embedding-class}
  \rho^*\eta_\theta(i)=\widetilde\beta|_{s=0}-m_i^*\theta
                    \quad\text{in }\CH^{n+1}(M_i,1).
\end{equation}
\end{definition}

We verify that \eqref{eq:embedding-class} determines a unique
class $\eta_\theta(i)$. Since $i$ is a closed immersion, the
zero scheme of $\Delta_i$ in \eqref{eq:difference-map} is the
diagonal in $X\times_\Bbbk X$.
Proposition~\ref{prop:normal-cone} identifies the normal cone
of the diagonal with $\mathcal T_i$ via $q_0$. Hence
\eqref{eq:cone-pushforward} gives $[Z_0]=[\mathcal T_i]$ as cycles on $V$.
Thus $(Z_0)_{\mathrm{red}}=\mathcal T_i$ and the multiplicity of $Z_0$
along $\mathcal T_i$ is one. Equations \eqref{eq:special-boundary}
and \eqref{eq:tangent-boundary} give
\[
 \partial_{\mathcal T_i}(\widetilde\beta|_{s=0})
          =[\mathcal T_i]=\partial_{\mathcal T_i}(m_i^*\theta).
\]
It follows from \eqref{eq:localization} that
$\widetilde\beta|_{s=0}-m_i^*\theta$ extends uniquely from
$M_i$ to $V$. Homotopy invariance identifies this extension
with the pullback of a unique class in $\CH^{n+1}(X,1)$
along the projection $V\to X$.

Let $\theta'$ be another class satisfying \eqref{eq:theta}.
By Proposition~\ref{prop:determinant}, we have
$\theta'-\theta=\pi^*\alpha$ for a unique $\alpha\in\CH^{n+1}(X,1)$.
Since $\pi\circ m_i=\rho$, replacing $\theta$ by $\theta'$ in
\eqref{eq:embedding-class} subtracts $\rho^*\alpha$ from the
right-hand side. It follows that
\[
                  \eta_{\theta'}(i)=\eta_\theta(i)-\alpha.
\]
In particular, for two embeddings $i,j$ of $X$ into $\A^N_\Bbbk$,
the difference $\eta_\theta(j)-\eta_\theta(i)$ is independent
of $\theta$.

For every field extension $L/\Bbbk$ we have
\[
                \eta_{\theta_L}(i_L)=(\eta_\theta(i))_L.
\]
Indeed, the construction of $\widetilde\beta$ commutes with
extension of scalars by Lemma~\ref{lem:normalization}, and
\eqref{eq:augmented-differential} gives $m_{i_L}=(m_i)_L$.
Thus $(\eta_\theta(i))_L$ satisfies \eqref{eq:embedding-class}
for $i_L$ and $\theta_L$. We write $\eta(i)$ when the choice
of $\theta$ is understood, using $\theta_L$ for embeddings
defined over $L$.

\begin{proposition}\label{prop:jacobian}
Let $i\colon X\hookrightarrow\A^N_\Bbbk$ be a closed embedding,
let $\Phi\in\Aut_\Bbbk(\A^N_\Bbbk)$ and put $j=\Phi\circ i$.
Write $J(\Phi)\in \Bbbk^\times$ for the Jacobian determinant of $\Phi$.
For any choice of $\theta$ satisfying \eqref{eq:theta}, the
classes defined by \eqref{eq:embedding-class} satisfy
\begin{equation}\label{eq:jacobian}
     \eta(j)-\eta(i)=-s_n(T_X)\cdot\{J(\Phi)\}
                    \quad\text{in }\CH^{n+1}(X,1).
\end{equation}
\end{proposition}

\begin{proof}
Put $V=X\times_\Bbbk\A^N_\Bbbk$. For $\ell=i,j$ let $I_\ell=\ell(X)$
with its closed subscheme structure. For $S=\Spec \Bbbk$ and
$a=\ell$, the morphism \eqref{eq:deformation-map} is
\[
 F_\ell\colon V\times_\Bbbk\A^1_{\Bbbk,s}\longrightarrow\A^N_\Bbbk,\qquad
 (x,w,s)\longmapsto\ell(x)+sw.
\]
Let $F_\ell^\times$ be its restriction to $V\times_\Bbbk\Gm{\Bbbk}$
and let $Z_\ell$ be the scheme-theoretic closure of
$(F_\ell^\times)^{-1}(I_\ell)$ in $V\times_\Bbbk\A^1_{\Bbbk,s}$.
Write $\beta_\ell$ and $\widetilde\beta_\ell$ for the classes
in \eqref{eq:image-class} and \eqref{eq:normalization} for $\ell$.

Define a morphism from $V\times_\Bbbk\Gm{\Bbbk}$ to itself by
\[
 \Psi^\times\colon (x,w,s)\longmapsto
 \left(x,\frac{\Phi(i(x)+sw)-\Phi(i(x))}{s},s\right).
\]
Each component of the numerator is divisible by $s$, so
$\Psi^\times$ extends to an endomorphism $\Psi$ of
$V\times_\Bbbk\A^1_{\Bbbk,s}$. Replacing
$\Phi$ by $\Phi^{-1}$ and $i$ by $j$ gives its inverse.
We have
\begin{equation}\label{eq:deformation-equivariance}
                    F_j\circ\Psi=\Phi\circ F_i.
\end{equation}
Since $\Phi(I_i)=I_j$, the automorphism $\Psi$ identifies the
inverse images of $I_i$ and $I_j$ under $F_i^\times$ and $F_j^\times$,
respectively. Taking scheme-theoretic closures gives
$\Psi(Z_i)=Z_j$.
Write $\Psi^\circ$ for the restriction of $\Psi$ from
$(V\times_\Bbbk\A^1_{\Bbbk,s})\setminus Z_i$ to
$(V\times_\Bbbk\A^1_{\Bbbk,s})\setminus Z_j$.

Let $\Phi^\circ\colon\A^N_\Bbbk\setminus I_i\to\A^N_\Bbbk\setminus I_j$
be the restriction of $\Phi$. Since the boundary maps commute
with pullback along the isomorphisms $\Phi$ and $\Psi$, we have
\[
 \partial_{I_i}((\Phi^\circ)^*\beta_j)=[I_i],\qquad
 \partial_{Z_i}((\Psi^\circ)^*\widetilde\beta_j)=[Z_i].
\]
The first equality and \eqref{eq:image-class} give
$(\Phi^\circ)^*\beta_j=\beta_i$.

For $c\in\Bbbk$, let $\Psi_c$ be the restriction of $\Psi$ to
the fiber at $s=c$. For $\ell=i,j$, put $F_{\ell,1}=F_\ell\circ\iota_1$
and denote its restriction by
\[
 F_{\ell,1}^\circ\colon V\setminus\iota_1^{-1}(Z_\ell)
               \longrightarrow\A^N_\Bbbk\setminus I_\ell.
\]
At $s=1$, \eqref{eq:deformation-equivariance} reads
$F_{j,1}\circ\Psi_1=\Phi\circ F_{i,1}$. Using
\eqref{eq:normalization} for $j$, we obtain
\[
 ((\Psi^\circ)^*\widetilde\beta_j)|_{s=1}
    =(F_{i,1}^\circ)^*(\Phi^\circ)^*\beta_j
    =(F_{i,1}^\circ)^*\beta_i.
\]
Thus $(\Psi^\circ)^*\widetilde\beta_j$ satisfies
\eqref{eq:normalization} for $i$. By Lemma~\ref{lem:normalization},
\begin{equation}\label{eq:beta-equivariance}
                      (\Psi^\circ)^*\widetilde\beta_j=\widetilde\beta_i.
\end{equation}

Write $D\Phi$ for the Jacobian matrix of $\Phi$. At $s=0$ we have
$\Psi_0(x,w)=(x,D\Phi(i(x))w)$. The chain rule gives
$d_xj=D\Phi(i(x))\circ d_xi$, so $\Psi_0$ restricts to an
isomorphism $\Psi_0^\circ\colon M_i\to M_j$. For $\ell=i,j$,
let $\rho_\ell\colon M_\ell\to X$ be the projection.
Then $\rho_j\circ\Psi_0^\circ=\rho_i$.
By \eqref{eq:augmented-differential},
\[
          m_j(\Psi_0^\circ(x,w))=D\Phi(i(x))\circ m_i(x,w).
\]
Since $\det D\Phi=J(\Phi)$ is a nonzero constant, $D\Phi$
defines a morphism $\A^N_\Bbbk\to\mathrm{GL}_{N,\Bbbk}$.
The action of $\mathrm{GL}_{N,\Bbbk}$ on $\mathcal U$ by
postcomposition gives an $\A^1$-homotopy over $X$
\[
 M_i\times_\Bbbk\A^1_\Bbbk\longrightarrow\mathcal U,\qquad
 (x,w,\tau)\longmapsto D\Phi(\tau i(x))\circ m_i(x,w)
\]
from $D\Phi(0)\cdot m_i$ to $m_j\circ\Psi_0^\circ$.
Homotopy invariance gives
\[
 (\Psi_0^\circ)^*m_j^*\theta=m_i^*(D\Phi(0)^*\theta).
\]
Since $\pi\circ m_i=\rho_i$, pulling back
\eqref{eq:theta-determinant} for $G=D\Phi(0)$ along $m_i$ yields
\[
       (\Psi_0^\circ)^*m_j^*\theta-m_i^*\theta
                       =\rho_i^*s_n(T_X)\cdot\{J(\Phi)\}.
\]

Restricting \eqref{eq:beta-equivariance} to $s=0$ gives
$(\Psi_0^\circ)^*(\widetilde\beta_j|_{s=0})=\widetilde\beta_i|_{s=0}$.
Pull back \eqref{eq:embedding-class} for $j$ along $\Psi_0^\circ$
and subtract \eqref{eq:embedding-class} for $i$. We obtain
\[
 \rho_i^*(\eta(j)-\eta(i))=-\rho_i^*s_n(T_X)\cdot\{J(\Phi)\}.
\]
The pullback $\rho_i^*$ factors as
\[
 \CH^{n+1}(X,1)\xrightarrow{\ \sim\ }\CH^{n+1}(V,1)
                 \longrightarrow\CH^{n+1}(M_i,1).
\]
The first map is pullback along the vector bundle projection
$V\to X$, hence an isomorphism. The second map is restriction
to $M_i$ and is injective
by \eqref{eq:localization} for $\mathcal T_i\subset V$.
Thus $\rho_i^*$ is injective, proving \eqref{eq:jacobian}.
\end{proof}

\subsection{A residue formula for a family with a double point}
Let $t$ be the coordinate on $\A^1_\Bbbk$. For $b\in\CH^n(X)$
and $v\in \Bbbk(t)^\times$, the residue map
\[
  \partial_{t=0}\colon\CH^{n+1}(X_{\Bbbk(t)},1)\longrightarrow\CH_0(X)
\]
satisfies
\begin{equation}\label{eq:residue-product}
 \partial_{t=0}(b_{\Bbbk(t)}\cdot\{v\})=\operatorname{ord}_{t=0}(v)\,b.
\end{equation}
Indeed, write $v=t^\nu u$ with $\nu=\operatorname{ord}_{t=0}(v)$
and $u\in \Bbbk[t]_{(t)}^\times$. The unit $u$ is regular and
invertible on some open neighborhood $V'$ of $0$.
Thus $b_{\Bbbk(t)}\cdot\{u\}$ extends to $X\times_\Bbbk V'$ and has
zero residue. Compatibility of the boundary with exterior
products gives
$\partial_{t=0}(b_{\Bbbk(t)}\cdot\{t\})=b$.

\begin{lemma}\label{lem:collision}
Put $S=\A^1_\Bbbk$ and $S^\circ=S\setminus\{0\}$. Let
$a\colon X_S\to\A^N_S$ be a finite unramified $S$-morphism,
where $X_S=X\times_\Bbbk S$. Assume that its restriction
$X_{S^\circ}\to\A^N_{S^\circ}$ is a closed immersion.
Let $a_0\colon X\to\A^N_\Bbbk$ be the fiber of $a$ at $t=0$.
Let $P,Q\in X(\Bbbk)$ be distinct. Assume that for every
algebraically closed extension $\Omega/\Bbbk$, the only
unordered pair of distinct points of $X(\Omega)$ identified
by $a_0$ is $\{P_\Omega,Q_\Omega\}$.
Put $T=X\times_\Bbbk X\times_\Bbbk S$ and suppose that the
differential
\[
 d_{(P,Q,0)}\Delta_a\colon
 T_PX\oplus T_QX\oplus \Bbbk\longrightarrow \Bbbk^N
\]
of the difference map $\Delta_a\colon T\to\A^N_\Bbbk$ in
\eqref{eq:difference-map} is an isomorphism.
Let $\xi_S\colon\Spec \Bbbk(t)\to S$ be the generic point of $S$
and write $a_{\xi_S}\colon X_{\Bbbk(t)}\hookrightarrow\A^N_{\Bbbk(t)}$
for the base change of $a$ along $\xi_S$. For every $\theta$
satisfying \eqref{eq:theta}, we have
\begin{equation}\label{eq:residue}
       \partial_{t=0}\eta_{\theta_{\Bbbk(t)}}(a_{\xi_S})=[P]+[Q]
                               \quad\text{in }\CH_0(X).
\end{equation}
\end{lemma}

\begin{proof}
Use the notation of Section~\ref{subsec:deformation} with
$S=\A^1_\Bbbk$. The only zeros of $\Delta_a$ off the diagonal
are $(P,Q,0)$ and $(Q,P,0)$. Interchanging the two factors
of $X\times_\Bbbk X$ changes the sign of $\Delta_a$. Thus at
each of these two points $z$ the differential
\[
             d_z\Delta_a\colon T_zT\longrightarrow \Bbbk^N
\]
is an isomorphism.
Write $\Delta_a=(g_1,\ldots,g_N)$ and let $\mathfrak m_z$ be
the maximal ideal of $\OO_{T,z}$. The classes of the $g_j$
form a basis of $\mathfrak m_z/\mathfrak m_z^2$, so the $g_j$
form a regular system of parameters in the regular local ring
$\OO_{T,z}$. In particular, $z$ is an isolated reduced point
of $\Delta_a^{-1}(0)$.

Let $p_1\colon T\to X_S$ be the projection $(x,x',t)\mapsto(x,t)$.
The fiber of $\Gamma_0\to\Delta_a^{-1}(0)$ over $z$ is the
normal cone $C_{\{z\}}T$. Since $q$ is the projection
forgetting $x'$, the composite
$C_{\{z\}}T\hookrightarrow\Gamma_0\xrightarrow{q_0}Z_0\hookrightarrow V$
factors through $V_{p_1(z)}$. The graph $\Gamma|_{s\ne0}$
of the morphism $\Delta_a/s$ in \eqref{eq:scaled-difference}
is given by $w_j=g_j/s$ for $1\leq j\leq N$.
By \eqref{eq:cone-algebra}, the morphism
$C_{\{z\}}T\to V_{p_1(z)}$ is given on coordinate rings by
\[
 \Bbbk[w_1,\ldots,w_N]\longrightarrow
 \bigoplus_{d\geq0}\mathfrak m_z^d/\mathfrak m_z^{d+1},
 \qquad w_j\longmapsto g_j\bmod\mathfrak m_z^2.
\]
The initial forms of the regular parameters $g_j$ freely
generate this graded algebra over $\Bbbk$. Hence $q_0$ maps
$C_{\{z\}}T$ isomorphically onto the fiber
$V_{p_1(z)}\simeq\A^N_\Bbbk$ over $\Bbbk$.

Let $D=\{(P,0),(Q,0)\}\subset X_S$ with its reduced structure.
By Proposition~\ref{prop:normal-cone}, $q_0$ maps the normal
cone of the diagonal isomorphically onto $\mathcal T_a$.
The normal cones at $(P,Q,0)$ and $(Q,P,0)$ map isomorphically
onto $V_{(P,0)}$ and $V_{(Q,0)}$, respectively.
Thus \eqref{eq:cone-pushforward} gives the equality of cycles on $V$
\begin{equation}\label{eq:special-cone}
                  [Z_0]=[\mathcal T_a]+[D\times_\Bbbk\A^N_\Bbbk].
\end{equation}
All three components have multiplicity one, so
\eqref{eq:special-boundary} gives
$\partial_{Z_0}(\widetilde\beta|_{s=0})=[Z_0]$.

Put $Y=X_S\setminus D$, $V_Y=Y\times_\Bbbk\A^N_\Bbbk$ and
$M_Y=\rho^{-1}(Y)$. Let $\rho_Y\colon M_Y\to Y$ be the
restriction of $\rho$. Taking complements of the supports in
\eqref{eq:special-cone} gives
\[
 V\setminus Z_0=M_a\setminus\rho^{-1}(D)=M_Y.
\]
Restricting \eqref{eq:special-boundary} and
\eqref{eq:tangent-boundary} to $V_Y$, we see that
$\widetilde\beta|_{s=0}$ and $(m_a^*\theta)|_{M_Y}$ both have
boundary $[\mathcal T_a\cap V_Y]$. Their difference extends
uniquely to $V_Y$ by \eqref{eq:localization}. Homotopy
invariance for the projection $V_Y\to Y$ gives a unique
class $\gamma\in\CH^{n+1}(Y,1)$ with
\begin{equation}\label{eq:family-class}
 \rho_Y^*\gamma=\widetilde\beta|_{s=0}-(m_a^*\theta)|_{M_Y}
                    \quad\text{in }\CH^{n+1}(M_Y,1).
\end{equation}
Pull back \eqref{eq:family-class} along the projection
$j\colon (M_Y)_{\xi_S}\to M_Y$, where
$(M_Y)_{\xi_S}=M_{a_{\xi_S}}$.
The pullback of \eqref{eq:augmented-differential} along
$V_{\xi_S}\to V$ defines $\widetilde m_{a_{\xi_S}}$, so
\[
 j^*\bigl((m_a^*\theta)|_{M_Y}\bigr)
     =m_{a_{\xi_S}}^*\theta_{\Bbbk(t)}.
\]
By Lemma~\ref{lem:normalization} and \eqref{eq:embedding-class},
we obtain $\gamma|_{X_{\Bbbk(t)}}=\eta(a_{\xi_S})$.

Since $m_a^*\theta$ is defined on $M_a$, its restriction to
$M_Y$ has zero boundary along $\rho^{-1}(D)$. Applying
$\partial_{\rho^{-1}(D)}$ to \eqref{eq:family-class} and
restricting \eqref{eq:special-boundary} and
\eqref{eq:special-cone} to $M_a$, we obtain
\[
 \partial_{\rho^{-1}(D)}(\rho_Y^*\gamma)
   =\partial_{\rho^{-1}(D)}(\widetilde\beta|_{s=0})
   =[\rho^{-1}(D)]\quad\text{in }\CH^0(\rho^{-1}(D)).
\]
The two irreducible components of $\rho^{-1}(D)$ are the
fibers of $\rho$ over $(P,0)$ and $(Q,0)$, each a nonempty
open subset of $\A^N_\Bbbk$. Since $\rho$ is smooth, flat pullback
\[
 \CH^0(D)\longrightarrow\CH^0(\rho^{-1}(D))
\]
sends the class of each point to the class of its fiber.
It therefore takes a basis to a basis. Since flat pullback
commutes with the boundary maps, we conclude that
$\partial_D\gamma=[D]$.

Let $\iota_D\colon D\hookrightarrow X\times_\Bbbk\{0\}$ be the
inclusion. The localization sequences for
$D\subset X\times_\Bbbk\{0\}\subset X_S$ give the commutative square
\[
\begin{tikzcd}[column sep=large]
 \CH^{n+1}(Y,1) \arrow[r,"\partial_D"]
                     \arrow[d,"\mathrm{res}"'] &
 \CH^0(D) \arrow[d,"(\iota_D)_*"] \\
 \CH^{n+1}(X_{S^\circ},1)
          \arrow[r,"\partial_{t=0}"'] & \CH_0(X).
\end{tikzcd}
\]
Here the left vertical map is restriction to $X_{S^\circ}$.
Since $\partial_D\gamma=[D]$, the residue of
$\gamma|_{X_{\Bbbk(t)}}=\eta(a_{\xi_S})$ at $t=0$ is
$(\iota_D)_*[D]=[P]+[Q]$, proving \eqref{eq:residue}.
\end{proof}

\section{Pairwise inequivalent copies of
  \texorpdfstring{$X$ in $\A^{2n+1}$}{X in affine space of dimension 2n+1}}%
\label{sec:collision}

\subsection{Zero-cycles and the finiteness of $\Aut_{\CC}(X)$}

\begin{lemma}\label{lem:point-classes}
Let $X$ be a smooth affine complex variety of positive dimension
with $\CH_0(X)_{\QQ}\ne0$. For every nonempty open subset $U\subset X$,
the points of $U(\CC)$ represent uncountably many distinct classes
in $\CH_0(X)_{\QQ}$.
\end{lemma}

\begin{proof}
Choose a smooth projective compactification $\overline X$ of $X$.
Since $X$ is affine of positive dimension, we can choose a point
$z\in(\overline X\setminus X)(\CC)$. For every $x\in X(\CC)$,
the cycle $[x]-[z]$ on $\overline X$ is algebraically equivalent
to zero and restricts to $[x]$ on $X$. Hence the subgroup of
algebraically trivial classes in $\CH_0(X)$ is all of $\CH_0(X)$.
By Schoen's theorem \cite[Theorem~4.1]{Schoen}, this subgroup
is either zero or of uncountable rank. Since
$\CH_0(X)_{\QQ}\ne0$, it follows that $\CH_0(X)_{\QQ}$ has
uncountable dimension over $\QQ$.

Choose an effective divisor on $\overline X$ whose support contains
$\overline X\setminus U$. The moving lemma on $\overline X$
allows us to move any zero-cycle off this divisor. Restricting to
$X$, we see that the classes of points of $U(\CC)$ span
$\CH_0(X)_{\QQ}$. Hence uncountably many of these classes are distinct.
\end{proof}

\begin{lemma}\label{lem:finite-aut}
Let $X$ be a smooth affine complex variety of positive dimension
with $\CH_0(X)_{\QQ}\ne0$. Then $\Aut_{\CC}(X)$ is finite.
\end{lemma}

\begin{proof}
Suppose that $\Aut_{\CC}(X)$ is infinite. Then $X$ is uniruled
by Jelonek's theorem \cite[\S~2 and Corollary~6.3]{JelonekQuasiAffine}.
In particular, every closed point $x\in X$ lies on a closed
integral rational curve $C\subset X$.

Since $C$ is affine, its normalization $\widetilde C$ is isomorphic
to an open subset of $\A^1_{\CC}$. Thus $\CH_0(\widetilde C)=0$.
Let $p$ be the finite morphism $\widetilde C\to C\hookrightarrow X$.
For any closed point $\widetilde x$ above $x$, we have
$[x]=p_*[\widetilde x]=0$ in $\CH_0(X)$. Hence $\CH_0(X)=0$,
a contradiction.
\end{proof}

\Needspace{7\baselineskip}
\subsection{A finite unramified morphism to $\A^{2n}$ with a prescribed double fiber}

\begin{lemma}\label{lem:prescribed-projection}
Let $X$ be a smooth affine complex variety of dimension $n\geq1$
and let $P,Q\in X(\CC)$ be distinct. There exist a finite
unramified morphism $f\colon X\to\A^{2n}_{\CC}$ and a finite
set $D\subset\A^{2n}_{\CC}(\CC)$ with the following properties.
\begin{enumerate}
\renewcommand{\theenumi}{(\roman{enumi})}
\renewcommand{\labelenumi}{\textup{\theenumi}}
\item\label{item:projection-tangents} We have $f(P)=f(Q)\in D$ and
\[
 d_Pf(T_PX)\oplus d_Qf(T_QX)=T_{f(P)}\A^{2n}_{\CC}.
\]
\item\label{item:projection-double-fibers} For every $d\in D$, the fiber $f^{-1}(d)$
consists of two reduced points.
\item\label{item:projection-other-fibers} Every geometric fiber of $f$ over
$\A^{2n}_{\CC}\setminus D$ has at most one point.
\end{enumerate}
\end{lemma}

\begin{proof}
\emph{Gluing $P$ and $Q$.}
Let $A=\CC[X]$ and let $\mathfrak m_P,\mathfrak m_Q\subset A$
be the maximal ideals of $P,Q$. Put
\[
 I=\mathfrak m_P\cap\mathfrak m_Q,\qquad
 B=\CC+I=\{a\in A\mid a(P)=a(Q)\}.
\]
The map $a\mapsto a(P)-a(Q)$ induces an isomorphism
$A/B\simeq\CC$ of vector spaces. Thus $A$ is finite over $B$,
and $B$ is a finitely generated $\CC$-algebra by the Artin--Tate lemma.
Put $Y=\Spec B$ and let $y\in Y$ be the point defined by $I$.
The inclusion $B\hookrightarrow A$ induces a finite morphism
$\nu\colon X\to Y$.
For $b\in I\setminus\{0\}$ we have $bA\subset B$, so $B_b=A_b$.
Hence $\nu$ is an isomorphism over $Y\setminus\{y\}$. Its fiber
over $y$ is $\Spec(A/I)$, the disjoint union of the two reduced
points $P,Q$.

The square of $I$ in $B$ is the same as in $A$, where it equals
$\mathfrak m_P^2\cap\mathfrak m_Q^2$. The Chinese remainder theorem
therefore gives
\[
 I/I^2\xrightarrow{\ \sim\ }
 \mathfrak m_P/\mathfrak m_P^2\oplus\mathfrak m_Q/\mathfrak m_Q^2.
\]
Dualizing, we obtain an isomorphism onto the Zariski tangent space at $y$,
\begin{equation}\label{eq:glued-tangent}
 T_PX\oplus T_QX\xrightarrow{\ \sim\ }T_yY,\qquad
 (v,w)\longmapsto d_P\nu(v)+d_Q\nu(w).
\end{equation}
In particular, $\nu$ is unramified.

\smallskip
\noindent\emph{A general linear projection.}
Choose a closed embedding of $Y$ into an affine space and adjoin
all quadratic monomials in the coordinates to obtain an embedding
$Y\hookrightarrow\A^m_{\CC}$. No three distinct points of $Y$ are
collinear in this embedding. Indeed, choose a linear form $\ell$
in the original coordinates taking distinct values at the three points.
Both $\ell$ and $\ell^2$ are linear in the enlarged set of coordinates,
and the map $(\ell,\ell^2)$ sends the three points to distinct points
of a parabola.

Let $\overline Y\subset\PP^m_{\CC}$ be the projective closure of $Y$
and let $H_\infty=\{t=0\}$ in homogeneous coordinates $[t:v]$.
Choose generators $F_1,\ldots,F_s$ of the defining ideal of
$Y\subset\A^m_{\CC}$. Consider the closed subscheme
\[
 Z=\{(z,[0:v])\in Y\times_{\CC}H_\infty\mid
               d_zF_i(v)=0\ \text{for }1\leq i\leq s\}.
\]
For each closed point $z\in Y$, the fiber of $Z\to Y$ over $z$
parametrizes the one-dimensional subspaces of the Zariski tangent space
$T_zY\subset\CC^m$. Over $Y\setminus\{y\}$ this projection is a
projective bundle of relative dimension $n-1$, while its fiber
over $y$ has dimension $2n-1$ by \eqref{eq:glued-tangent}.
Thus $\dim Z=2n-1$. Write $p_2\colon Z\to H_\infty$ for the
second projection.

Let $H$ be the affine space of linear maps $\CC^m\to\CC^{2n}$.
For general $\pi\in H$, the center of the projection
$[t:v]\mapsto[t:\pi(v)]$ is a general linear subspace of
codimension $2n$ in $H_\infty$. Since
$\dim(\overline Y\setminus Y)\leq n-1$, the center misses
$\overline Y$. The projection thus defines a morphism
$\overline Y\to\PP^{2n}_{\CC}$ whose inverse image of the chart
$t\ne0$ is $Y$. Hence $\pi|_Y$ is proper and affine, so it is finite.

Since $\dim\overline{p_2(Z)}\leq 2n-1$, the center also misses
$p_2(Z)$. By the definition of $Z$, this means that
\[
 \ker d_z(\pi|_Y)=T_zY\cap\ker\pi=\{0\}
               \qquad\text{for every closed point }z\in Y.
\]
Thus $\pi|_Y$ is unramified. Since $\dim T_yY=2n$,
the differential $d_y(\pi|_Y)$ is an isomorphism.

\smallskip
\noindent\emph{Double fibers.}
For $r=2,3$, let $\operatorname{Conf}_r(Y)\subset Y^r$ be the
open subset of ordered $r$-tuples of pairwise distinct points.
Consider the incidence schemes
\[
 \Sigma_r=\{(\pi,z_1,\ldots,z_r)\in H\times_{\CC}\operatorname{Conf}_r(Y)
       \mid \pi(z_1)=\cdots=\pi(z_r)\}.
\]
Put $h=\dim H$. Since no three distinct points of $Y$ are
collinear, the vectors $z_i-z_1$, $2\leq i\leq r$, are linearly
independent for every tuple in $\operatorname{Conf}_r(Y)$.
Thus the equations $\pi(z_i-z_1)=0$ for $2\leq i\leq r$ impose
$2n(r-1)$ independent linear conditions on $\pi$. The projection
$\Sigma_r\to\operatorname{Conf}_r(Y)$ is therefore a vector
bundle of rank $h-2n(r-1)$. The space
$\operatorname{Conf}_r(Y)$ has dimension $rn$. The second
projection identifies the locus $z_1=y$ in
$\operatorname{Conf}_2(Y)$ with $Y\setminus\{y\}$, which
has dimension $n$. Thus we obtain
\[
 \dim\Sigma_2=h,\qquad \dim\Sigma_3=h-n,\qquad
 \dim(\Sigma_2\cap\{z_1=y\})=h-n.
\]
Hence the general fiber of $\Sigma_2\to H$ is finite, possibly
empty. Since $n\geq1$, a general $\pi\in H$ identifies no three
distinct points of $Y$ and identifies no point of
$Y\setminus\{y\}$ with $y$.

Fix a general $\pi\in H(\CC)$ and put
\[
 f=(\pi|_Y)\circ\nu,\qquad
 D=\{\pi(y)\}\cup
 \{\pi(z_1)\mid(\pi,z_1,z_2)\in\Sigma_2(\CC)\}.
\]
Then $f$ is finite and unramified. Since $f(P)=f(Q)=\pi(y)$,
the isomorphisms \eqref{eq:glued-tangent} and $d_y(\pi|_Y)$
give \ref{item:projection-tangents}.

The fiber of $f$ over $\pi(y)$ consists of $P,Q$. Over each
other point of $D$, the projection identifies exactly two points
of $Y\setminus\{y\}$, where $\nu$ is an isomorphism. These fibers
of $f$ are reduced since $f$ is unramified. This proves \ref{item:projection-double-fibers}.

Finally, the fiber $\Sigma_{2,\pi}$ of $\Sigma_2\to H$ over
$\pi$ is finite over $\CC$, so $D$ is finite. Let $\xi$ be a
geometric point of $\A^{2n}_{\CC}\setminus D$. Since
$\pi(y)\in D$ and $\nu$ is an isomorphism over
$Y\setminus\{y\}$, it induces an isomorphism between the fibers
of $f$ and $\pi|_Y$ over $\xi$. Two distinct points in the fiber
of $\pi|_Y$ over $\xi$ would define a geometric point of
$\Sigma_{2,\pi}$. This point would factor through a $\CC$-point
of $\Sigma_{2,\pi}$, so the image of $\xi$ would lie in $D$
by the definition of $D$. This contradiction proves
\ref{item:projection-other-fibers}.
\end{proof}

\subsection{A family of morphisms to $\A^{2n+1}$ with a single double point at $t=0$}

\begin{proposition}\label{prop:family}
Let $X$ be a smooth affine complex variety of dimension $n\geq1$
and let $P,Q\in X(\CC)$ be distinct. Put $S=\A^1_{\CC}$ with
coordinate $t$ and $S^\circ=S\setminus\{0\}$. There exist
a morphism $f\colon X\to\A^{2n}_{\CC}$ and regular functions
$u,h\in\CC[X]$ such that, with $a_t=(f,u+th)$, the family
\begin{equation}\label{eq:family}
 a\colon X\times_{\CC} S\longrightarrow\A^{2n+1}_{\CC}\times_{\CC} S,\qquad
 (x,t)\longmapsto(a_t(x),t),
\end{equation}
has the following properties.
\begin{enumerate}
\renewcommand{\theenumi}{(\roman{enumi})}
\renewcommand{\labelenumi}{\textup{\theenumi}}
\item The $S$-morphism $a$ is finite and unramified.
\item The restriction
\[
 a|_{X\times_{\CC}S^\circ}\colon X\times_{\CC}S^\circ
        \longrightarrow\A^{2n+1}_{\CC}\times_{\CC}S^\circ
\]
is a closed immersion.
\item\label{item:family-double-point}
For every algebraically closed extension $\Omega/\CC$,
the only unordered pair of distinct points of $X(\Omega)$
identified by $a_0$ is $\{P_\Omega,Q_\Omega\}$.
\item The differential of the difference map
\[
 \Delta_a\colon X\times_{\CC}X\times_{\CC} S
             \longrightarrow\A^{2n+1}_{\CC},\qquad
 (x,x',t)\longmapsto a_t(x')-a_t(x)
\]
is an isomorphism at $(P,Q,0)$.
\end{enumerate}
\end{proposition}

\begin{proof}
Choose $f\colon X\to\A^{2n}_{\CC}$ and the finite set $D$
as in Lemma~\ref{lem:prescribed-projection}. Write
$D=\{y_0,\ldots,y_m\}$ with $y_0=f(P)=f(Q)$. For $0\le r\le m$
write $f^{-1}(y_r)=\{P_r,Q_r\}$, where $P_0=P$ and $Q_0=Q$.
Since these $2m+2$ points are distinct, the Chinese remainder
theorem allows us to choose $u,h\in\CC[X]$ such that
\begin{equation}\label{eq:double-fiber-values}
 \begin{aligned}
 (u(P_0),u(Q_0))&=(0,0), & (h(P_0),h(Q_0))&=(1,0),\\
 (u(P_r),u(Q_r))&=(0,1), & (h(P_r),h(Q_r))&=(0,0)
                                      &&(1\le r\le m).
 \end{aligned}
\end{equation}

The graph of $u+th$ defines a closed immersion
$X\times_{\CC} S\hookrightarrow X\times_{\CC} S\times_{\CC}\A^1_{\CC}$.
Composing it with $f\times_{\CC}\operatorname{id}_{S\times_{\CC}\A^1_{\CC}}$
and permuting the last two coordinates gives $a$.
Since $f$ is finite and unramified, so is $a$.

Let $\Omega/\CC$ be an algebraically closed extension and
regard the $P_r$ and $Q_r$ as $\Omega$-points of $X$.
By Lemma~\ref{lem:prescribed-projection}, the unordered pairs
of distinct $\Omega$-points identified by $f$ are precisely
$\{P_r,Q_r\}$ for $0\le r\le m$. For the fiber
$a_\tau\colon X_\Omega\to\A^{2n+1}_\Omega$ at $\tau\in\Omega$,
\eqref{eq:double-fiber-values} gives
\[
 a_\tau(P_r)=a_\tau(Q_r)
 \quad\Longleftrightarrow\quad r=0\ \text{and}\ \tau=0.
\]
This proves \ref{item:family-double-point} and shows that $a_\tau$ is injective
on $\Omega$-points for every $\tau\in\Omega^\times$.
Since $a$ is an $S$-morphism and $\Omega$ was arbitrary,
$a|_{X\times_{\CC} S^\circ}$ is universally injective.
This restriction is finite and unramified, hence a closed
immersion.

By part~\ref{item:projection-tangents} of Lemma~\ref{lem:prescribed-projection}, the map
\[
 T_PX\oplus T_QX\longrightarrow T_{f(P)}\A^{2n}_{\CC},\qquad
 (v,w)\longmapsto d_Qf(w)-d_Pf(v)
\]
is an isomorphism. Under the standard identification
$T_{f(P)}\A^{2n}_{\CC}\simeq\CC^{2n}$ it is the differential
of $(x,x')\mapsto f(x')-f(x)$ at $(P,Q)$.
The first $2n$ components of $\Delta_a$ are independent of $t$,
and the derivative of the last component with respect to $t$
at $(P,Q,0)$ is $h(Q)-h(P)=-1$ by \eqref{eq:double-fiber-values}.
Thus $d_{(P,Q,0)}\Delta_a$ is an isomorphism.
\end{proof}

\subsection{Inequivalence of $a_\lambda(X)$ and $a_\mu(X)$
for algebraically independent parameters}

\begin{proposition}\label{prop:comparison}
Let $\Bbbk\subset\CC$ be an algebraically closed subfield and let
$X_\Bbbk$ be a smooth affine $\Bbbk$-variety of dimension $n\geq1$.
Put $X=X_\Bbbk\times_\Bbbk\CC$.
Assume that every $\CC$-automorphism of $X$ is defined over $\Bbbk$.

Let $P,Q\in X_\Bbbk(\Bbbk)$ be distinct. Put $S=\A^1_\Bbbk$ with coordinate
$t$ and $S^\circ=S\setminus\{0\}$. Let
\[
 a\colon X_\Bbbk\times_\Bbbk S\longrightarrow\A^{2n+1}_\Bbbk\times_\Bbbk S
\]
be a finite unramified $S$-morphism whose restriction
\[
 a|_{X_\Bbbk\times_\Bbbk S^\circ}\colon X_\Bbbk\times_\Bbbk S^\circ
              \longrightarrow\A^{2n+1}_\Bbbk\times_\Bbbk S^\circ
\]
is a closed immersion. For every field extension $F/\Bbbk$
and every $c\in F$, let $a_c\colon X_F\to\A^{2n+1}_F$
be the base change of $a$ along the $F$-point of $S$ given by $t=c$.
Assume that for every algebraically closed extension
$\Omega/\Bbbk$, the only unordered pair of distinct points of
$X_\Bbbk(\Omega)$ identified by $a_0$ is $\{P_\Omega,Q_\Omega\}$.
Assume also that the differential $d_{(P,Q,0)}\Delta_a$ of the
difference map \eqref{eq:difference-map} is an isomorphism.
Suppose further that
\begin{equation}\label{eq:choice-pair}
 [P_{\CC}]+[Q_{\CC}]\notin\operatorname{span}_{\QQ}\{s_n(T_X)\}
                 \quad\text{in }\CH_0(X)_{\QQ}.
\end{equation}
Let $\lambda,\mu\in\CC^\times$ be algebraically independent
over $\Bbbk$. Then the embedded varieties $a_\lambda(X)$ and
$a_\mu(X)$ are inequivalent in $\A^{2n+1}_{\CC}$.
\end{proposition}

\begin{proof}
Suppose that the embedded varieties $a_\lambda(X)$ and
$a_\mu(X)$ are equivalent in $\A^{2n+1}_{\CC}$. Then there exist
$\Phi\in\Aut_{\CC}(\A^{2n+1}_{\CC})$ and $\sigma\in\Aut_{\CC}(X)$
such that
\begin{equation}\label{eq:equivalence}
                    a_\mu=\Phi\circ a_\lambda\circ\sigma.
\end{equation}
Put $L=\Bbbk(\lambda)$ and $K=L(\mu)$. Since $\sigma$ is defined
over $\Bbbk$, there is an embedding
$b\colon X_L\hookrightarrow\A^{2n+1}_L$ with
$b_{\CC}=a_\lambda\circ\sigma$. Let
\[
 a_L\colon X_L\times_L\A^1_L\longrightarrow
           \A^{2n+1}_L\times_L\A^1_L
\]
be the base change of $a$ to $L$. The isomorphism
$L(t)\to K$ sending $t$ to $\mu$ identifies the generic fiber
of $a_L$ with
$a_\mu\colon X_K\hookrightarrow\A^{2n+1}_K$.
Its base change to $\CC$ is the embedding on the left-hand
side of \eqref{eq:equivalence}.

Let $A\subset\CC$ be the $K$-algebra generated by the coefficients
of the coordinate polynomials of $\Phi$ and $\Phi^{-1}$.
Then $\Phi$ descends to an $A$-automorphism $\Phi_A$ of
$\A^{2n+1}_A$.
Write $b_A$ and $(a_\mu)_A$ for the base changes of $b$ and
$a_\mu$ to $A$ via $L\hookrightarrow A$ and $K\hookrightarrow A$,
respectively.
Since $A\otimes_K K[X_K]$ injects into $\CC[X]$,
\eqref{eq:equivalence} gives
\[
                    \Phi_A\circ b_A=(a_\mu)_A.
\]
Choose a closed point $z\in\Spec A$. The field $\kappa(z)$ is
finite over $K$ since $A$ is a finitely generated $K$-algebra.
Let $K'$ be a Galois closure of $\kappa(z)/K$. Base change along
$A\to\kappa(z)\hookrightarrow K'$ gives an automorphism $\Phi'$
of $\A^{2n+1}_{K'}$ satisfying
$\Phi'\circ b_{K'}=(a_\mu)_{K'}$.

Let $\mathcal U_\Bbbk$ and $W_\Bbbk$ be the schemes of
Proposition~\ref{prop:determinant} for $X_\Bbbk$. By
\eqref{eq:theta}, we may choose a class
$\vartheta\in\CH^{n+1}(\mathcal U_\Bbbk,1)_{\QQ}$ with
$\partial_{W_\Bbbk}\vartheta=[W_\Bbbk]$.
For an embedding $i$ over an extension $F/\Bbbk$,
write $\eta(i)=\eta_{\vartheta_F}(i)$.
Let $p\colon X_{K'}\to X_K$ be the projection. Apply
\eqref{eq:jacobian} to $b_{K'}$ and $\Phi'$ over $K'$.
Since the construction of $\eta(i)$ commutes with extension
of scalars and $\{J(\Phi')^{-1}\}=-\{J(\Phi')\}$, we obtain
\begin{equation}\label{eq:comparison-pullback}
 p^*\bigl(\eta(a_\mu)-\eta(b_K)\bigr)
       =p^*s_n(T_{X_K})\cdot\{J(\Phi')^{-1}\}
                \quad\text{in }\CH^{n+1}(X_{K'},1)_{\QQ}.
\end{equation}

Put $v=N_{K'/K}(J(\Phi')^{-1})$. The group
$\operatorname{Gal}(K'/K)$ fixes $p^*s_n(T_{X_K})$ and
$p^*(\eta(a_\mu)-\eta(b_K))$.
The sum of the conjugates of $\{J(\Phi')^{-1}\}$ is $p^*\{v\}$.
Summing the conjugates of \eqref{eq:comparison-pullback}
therefore gives the pullback along $p$ of
\begin{equation}\label{eq:norm}
 [K':K]\bigl(\eta(a_\mu)-\eta(b_K)\bigr)=s_n(T_{X_K})\cdot\{v\}
                 \quad\text{in }\CH^{n+1}(X_K,1)_{\QQ}.
\end{equation}
Since $p_*p^*=[K':K]\operatorname{id}$ \cite[(4.1)]{LevineHigher},
the homomorphism
\[
 p^*\colon\CH^{n+1}(X_K,1)_{\QQ}
       \longrightarrow\CH^{n+1}(X_{K'},1)_{\QQ}
\]
has left inverse $[K':K]^{-1}p_*$. Thus \eqref{eq:norm} holds
over $K$.

Via the $L$-isomorphism $K\xrightarrow{\sim}L(t)$, $\mu\mapsto t$,
we regard $v$ as an element of $L(t)^\times$ and \eqref{eq:norm}
as an equality in $\CH^{n+1}(X_{L(t)},1)_{\QQ}$.
Since $a_\mu$ corresponds to the generic fiber of $a_L$,
\eqref{eq:residue} gives $\partial_{t=0}\eta(a_\mu)=[P_L]+[Q_L]$.

Let $\pi_1$ and $\pi_2$ be the projections of
$X_L\times_L\A^1_L$ onto $X_L$ and $\A^1_L$, respectively.
Since the construction of $\eta$ commutes with extension of
scalars, $\pi_1^*\eta(b)$ restricts to $\eta(b_K)$ on the
generic fiber $X_{L(t)}$ of $\pi_2$. Thus
$\partial_{t=0}\eta(b_K)=0$.

Applying $\partial_{t=0}$ to \eqref{eq:norm} and using
\eqref{eq:residue-product} for $s_n(T_{X_L})$, we obtain
\[
      [K':K]\bigl([P_L]+[Q_L]\bigr)
             =\operatorname{ord}_{t=0}(v)\,s_n(T_{X_L})
          \quad\text{in }\CH_0(X_L)_{\QQ}.
\]
Pulling back along the projection $X\to X_L$ and dividing
by $[K':K]$, we find
\[
 [P_{\CC}]+[Q_{\CC}]
   =\frac{\operatorname{ord}_{t=0}(v)}{[K':K]}\,s_n(T_X)
                  \quad\text{in }\CH_0(X)_{\QQ},
\]
contrary to \eqref{eq:choice-pair}.
\end{proof}

\subsection{Proof of Theorem~\ref{thm:continuum}}

\begin{proof}
Fix $P\in X(\CC)$.
Apply Lemma~\ref{lem:point-classes} to $X$ with
$U=X\setminus\{P\}$. As $Q$ ranges over $U(\CC)$, the sums
$[P]+[Q]$ take uncountably many values in $\CH_0(X)_{\QQ}$.
There are at most countably many rational multiples of $s_n(T_X)$.
We can therefore choose $Q\in U(\CC)$ such that
\[
             [P]+[Q]\notin\operatorname{span}_{\QQ}\{s_n(T_X)\}.
\]

For $P$ and $Q$, choose $f,u,h$ as in Proposition~\ref{prop:family}.
By Lemma~\ref{lem:finite-aut}, $\Aut_{\CC}(X)$ is finite.
We can therefore choose a countable algebraically closed subfield
$\Bbbk\subset\CC$ and a smooth geometrically integral affine model
$X_\Bbbk$ of $X$ over which $P,Q,f,u,h$ and every automorphism of
$X$ are defined. Write $P_\Bbbk,Q_\Bbbk\in X_\Bbbk(\Bbbk)$ for
the points whose base changes to $\CC$ are $P,Q$. Then
\eqref{eq:choice-pair} holds for $P_\Bbbk,Q_\Bbbk$ by our
choice of $Q$.

Put $S=\A^1_\Bbbk$ and $S^\circ=S\setminus\{0\}$. Let $a$ be the
family \eqref{eq:family} over $\Bbbk$. The morphism $a$ is finite
and unramified, and its restriction to $X_\Bbbk\times_\Bbbk S^\circ$
is a closed immersion into $\A^{2n+1}_\Bbbk\times_\Bbbk S^\circ$,
since these properties descend along the faithfully flat
extension $\CC/\Bbbk$. At $t=0$ the points $P_\Bbbk,Q_\Bbbk$ have the same
image. The locus of ordered pairs of distinct points with the
same image under $a_0$, after removing $(P_\Bbbk,Q_\Bbbk)$ and $(Q_\Bbbk,P_\Bbbk)$,
is empty since its base change to $\CC$ is empty.
The differential $d_{(P_\Bbbk,Q_\Bbbk,0)}\Delta_a$ is an isomorphism
because it becomes an isomorphism over $\CC$.

Over $(S^\circ)_{\CC}=\Gm{\CC}$, the morphism $a_{\CC}$
restricts to a closed immersion
\[
 i\colon X\times_{\CC}\Gm{\CC}\hookrightarrow
          \A^{2n+1}_{\CC}\times_{\CC}\Gm{\CC},\qquad
 (x,t)\longmapsto(i_t(x),t),
\]
where $i_t=a_t$. Declare two parameters $\lambda,\mu\in\CC^\times$ equivalent
if $i_\lambda(X)$ and $i_\mu(X)$ are equivalent in
$\A^{2n+1}_{\CC}$.

Suppose that an equivalence class $E$ is uncountable.
Since $\Bbbk$ is countable, we can choose $\lambda\in E$
transcendental over $\Bbbk$. The field $\Bbbk(\lambda)$ is also
countable, so we can choose $\mu\in E$ transcendental over
$\Bbbk(\lambda)$. Then $\lambda$ and $\mu$ are algebraically
independent over $\Bbbk$. Proposition~\ref{prop:comparison}
implies that $i_\lambda(X)$ and $i_\mu(X)$ are inequivalent,
a contradiction.
\end{proof}

\subsection*{AI disclosure}
The author used ChatGPT (OpenAI) to help develop and draft mathematical
arguments and examples, search the literature, edit the prose, and
prepare the \LaTeX{} source. The author is responsible for the final text,
including its mathematical claims, proofs, and references.

\subsection*{Acknowledgements}
The author is grateful to Professor Alexey Kanel-Belov for introducing him to various problems in affine algebraic geometry. He also thanks Alexander Frolov and Ivan Dorofeev for useful discussions.

The study has been funded within the framework of the HSE University Basic Research Program
(HSE-BR-2025-060).

\bibliographystyle{amsplain}
\bibliography{inequivalent_embeddings_15}
\end{document}